\documentclass[12pt]{amsart}

\usepackage[margin=1in]{geometry}
\usepackage{amsmath, amssymb, amsthm, mathtools}
\usepackage{enumitem}
\usepackage{graphicx}
\usepackage{hyperref}
\usepackage{cleveref}
\usepackage{mathrsfs}
\usepackage{bm}
\usepackage{setspace}
\usepackage[dvipsnames]{xcolor}
\usepackage{fancyhdr}

\hypersetup{
    colorlinks=true,
    linkcolor=black,
    citecolor=black,
    urlcolor=black
}

\newtheorem{theorem}{Theorem}[section]
\newtheorem{lemma}[theorem]{Lemma}

\newtheorem{corollary}[theorem]{Corollary}

\theoremstyle{definition}
\newtheorem{definition}[theorem]{Definition}

\theoremstyle{remark}

\newcommand{\R}{\mathbb{R}}

\newcommand{\Z}{\mathbb{Z}}

\DeclareMathOperator{\spro}{{SPro}}

\newcommand{\mat}[1]{\begin{pmatrix} #1 \end{pmatrix}}
\DeclareMathOperator{\pro}{{Pro}}

\title[Order-two orbits and orthomesy on ASM and TSSCPP]{Order-two orbits and orthomesy on alternating sign matrices and totally symmetric self-complementary plane partitions}
    
\author{Cade Gibson and Jessica Striker}

\date{\today}

\begin{document}
\address{Department of Mathematics, North Dakota State University, Fargo, ND, USA}
\email{cade.gibson@ndsu.edu, jessica.striker@ndsu.edu}

\begin{abstract}
We analyze toggle group dynamics on two closely related posets derived from the tetrahedral poset: the alternating sign matrix (ASM) poset and the totally symmetric self-complementary plane partition (TSSCPP) poset. Using the self-duality of the ASM poset, we establish a dual-complement symmetry for the toggle group action of superpromotion; this yields an instance of the \emph{orthomesy phenomenon} in which the average value of a statistic on certain orbits of an action equals the global average. We also examine the order-two orbits of the ASM and TSSCPP posets under superpromotion and toggle promotion, respectively. We give explicit bijections between the order-two superpromotion orbits of the ASM poset $A_{2n+2}$ and the set of $n\times n$ alternating sign matrices, and between the order-two promotion orbits of the TSSCPP poset $T_{2n+2}$ and the set of totally symmetric self-complementary plane partitions in a $2n\times 2n\times 2n$ box.
\end{abstract}
\maketitle

\section{Introduction} 
  \emph{Toggle group actions} \cite{CameronFonDerFlaass1995,StrikerWilliams2012} provide a natural framework for studying dynamics on finite combinatorial structures. Given a partially ordered set (poset), one can associate to it the set of order ideals and define local involutions, called \emph{toggles}, that modify an order ideal at a single element while preserving the order ideal property. Composing toggles in structured ways produces interesting actions such as \emph{promotion} and \emph{rowmotion}. These actions can often exhibit striking regularities, including periodicity, symmetry, and \emph{homomesy} \cite{propp_roby_homomesy_2015}. See \cite{roby2016dac,striker2017dac} for introductions to these central topics in dynamical algebraic combinatorics.

In this paper, we study toggle dynamics on two closely related posets: the \emph{alternating sign matrix} (ASM) poset and the \emph{totally symmetric self-complementary plane partition} (TSSCPP) poset. Both posets provide order ideal models for classical objects in enumerative combinatorics and admit natural toggle actions. They are also both subposets of the \emph{tetrahedral poset}, as studied in \cite{Striker2011}. ASMs and TSSCPPs have a rich history and deep connections to statistical physics and integrable systems; they are also known to be equinumerous \cite{AndrewsTSSCPP,Zeilberger,KuperbergASMpf}, but no explicit bijection has been found. We focus primarily on the structure of their order-two orbits of certain toggle group actions and connections with other classical combinatorial objects.

We first study \emph{superpromotion} on the ASM poset $A_{n}$, a toggle group action defined in~\cite[Section 8]{StrikerWilliams2012} because of the similarity of its orbit structure to \emph{rowmotion} on the TSSCPP poset. In fact, these actions have the same orbit structure up to $n=4$ and only diverge slightly in $n=5$: ASM superpromotion has all orbits of size $13$, while TSSCPP rowmotion has all orbits of size $13$ except for one orbit of size $26$ and one orbit of size $39$. For $n=6$ and beyond, the orbit sizes vary more, but for both actions, the most frequent orbit   size is $3n-2$ (see \cite[Figure 22]{StrikerWilliams2012}). In fact, the data indicates there may be projections to objects that rotate with order $3n-2$, as an instance of the \emph{resonance phenomenon}; see \cite[Section 5]{DilksPechenikStriker2017}.

The self-duality of the ASM poset gives rise to a natural dual-complement involution on its order ideals. We show in Theorem~\ref{thm:commute} that this involution conjugates superpromotion to its inverse, yielding a symmetry of superpromotion orbits. This symmetry implies that orbits preserved by the dual-complement involution exhibit the dynamical property of {orthomesy}, recently defined in \cite{banaian_orbitmesy}. An orbit of an action exhibits \emph{orthomesy} with respect to a statistic if the average value of the statistic on the orbit equals the global average value of that statistic; if all orbits are orthomesic, the statistic is \emph{homomesic} under the action~\cite{propp_roby_homomesy_2015}. We show that  a natural class of orbits, namely the orbits containing an order ideal fixed by the dual-complement involution, exhibits orthomesy with respect to the cardinality statistic.  For $n\leq 6$, every superpromotion orbit has cardinality average equal to $\frac12|A_n|$, but for $n=7$, this is no longer true. So cardinality is not homomesic under superpromotion on the ASM poset. But it would be interesting to classify the orthomesic orbits.

We furthermore study order-two orbits of superpromotion on the set of order ideals of the ASM poset and prove in Theorem~\ref{thm:order2_ASM} a curious enumeration. We give an explicit construction of these orbits and encode them by binary strings satisfying a collection of conditions. A structural property of these strings allows their sections to be interpreted as the rows of a \emph{monotone triangle}. We prove that this correspondence is a bijection, obtaining
  $$\text{order-two superpromotion orbits of }A_{2n+2}\longleftrightarrow\text{order    }n\text{ monotone triangles}.$$
  Since monotone triangles are in bijection with alternating sign matrices, it follows that the number of order-two superpromotion orbits of $A_{2n+2}$ is equal to the number of $n\times n$ alternating sign matrices. Thus, the enumeration of alternating sign matrices is directly linked to the structure of superpromotion orbits.

In Theorem \ref{thm:order2_TSSCPP}, we prove a similar result for the toggle group action of \emph{promotion} on the set of order ideals of the TSSCPP poset. As with the ASM poset, cardinality is not generally homomesic under promotion; here the failure of homomesy first occurs when $n=4$. Nevertheless, the order-two promotion orbits exhibit the same prominent connection with the alternating sign matrix enumeration. Again, we give an explicit construction of the order-two orbits and use a binary string encoding to connect the sections of these binary strings to the rows of \emph{magog triangles}. Thus, we have
$$\text{order-two promotion orbits of }T_{2n+2}\longleftrightarrow\text{order }n\text{ magog triangles}.$$
Magog triangles are in bijection with TSSCPPs, and hence the enumeration of order-two promotion orbits of $T_{2n+2}$ follows that of TSSCPPs in a $2n\times 2n\times 2n$ box. 

The paper is organized as follows. We begin in Section~\ref{sec:tog} by introducing the notions from dynamical algebraic combinatorics used throughout the paper, including the toggle group, promotion via lattice projections, and orthomesy.
Next, in Section \ref{sec:asm}, we introduce the ASM poset and the action of superpromotion. Section~\ref{sec:ASM_results} contains our main results on the ASM poset, beginning with its dual-complement symmetry under superpromotion. We then study cardinality orthomesy and the order-two superpromotion orbits, culminating in a bijection between these orbits and monotone triangles. Finally, in Section \ref{sec:TSSCPP}, we introduce the TSSCPP poset, study its order-two promotion orbits, and formulate a correspondence with magog triangles.

\section{Dynamical algebraic combinatorics background}
\label{sec:tog}
In this section, we discuss necessary background on the toggle group, toggle promotion via lattice projections, and orthomesy. We assume familiarity with basic poset terminology, as in~\cite[Ch.~3]{StanleyEC1}.

\subsection{The toggle group}
\label{sec:toggle}
In this section, we introduce the building blocks of the actions we are interested in studying. These building blocks are called toggles, and we can compose them in different orders to create new actions.

Let $J(P)$ denote the set of order ideals of a finite poset $P$. Following \cite{CameronFonDerFlaass1995,StrikerWilliams2012}, for each element $x\in P$, we define the \emph{toggle} at $x$, denoted $\tau_x$, as a map
$$\tau_x:J(P)\to J(P),$$
given by 
$$\tau_x(I)=\left\{\begin{array}{lll}I\cup\{x\}&\text{if }x\notin I \text{ and }I\cup\{x\}\in J(P), \\ I\setminus\{x\}\,&\text{if }x\in I \text{ and }I\setminus\{x\}\in J(P), \\ I\,\,\,\,\,\,\,\,\,\,\,\,\,\,\,\,&\text{otherwise.}\end{array}\right.$$
Intuitively, the toggle $\tau_x$ attempts to switch the membership of $x$ while preserving the order ideal property. From the definition, each toggle is an involution; that is, $\tau^2_x=\text{id}$ for every $x\in P$. The group $\langle\tau_x:x\in P\rangle$ generated by all the toggles of $P$ is called the \emph{toggle group} of $P$,  and any two toggles $\tau_x$ and $\tau_y$ commute whenever the elements $x$ and $y$ are not in a covering relation \cite{CameronFonDerFlaass1995}.

\subsection{Lattice projections and toggle promotion}
\label{sec:lattice}
We now review the definition of a lattice projection and the toggle group action of promotion, following \cite[Section 3]{DilksPechenikStriker2017}. A \emph{rank function} defined on a poset $P$ is a function $\text{rk}:P\rightarrow\mathbb{Z}$ such that if an element $y$ covers another element $x$, then $\text{rk}(y)=\text{rk}(x)+1$. 
    A \emph{lattice projection} of dimension $n$ of a ranked poset $P$ is a function $\pi:P\to\Z^n$  that preserves the order and rank function of $P$. This projection in $\Z^n$ has rank function that is the sum of the coordinates and order that is the componentwise comparison. 
In order to define promotion, we will define hyperplane toggles. For a poset $P$, an $n$-dimensional lattice projection $\pi$ of $P$, a direction $v=(v_1,...,v_n)$ with $v_i\in\{\pm1\}$, let $T^i_{\pi,v}$ denote the product of toggles $\tau_x$ for all elements $x\in P$ that lie on the affine hyperplane defined by the standard inner product $\langle \pi(x),v\rangle=i$ (this is the identity function if no such $x$ exists). 

\begin{figure}[htbp]
    \centering
    \includegraphics[width=0.22\linewidth]{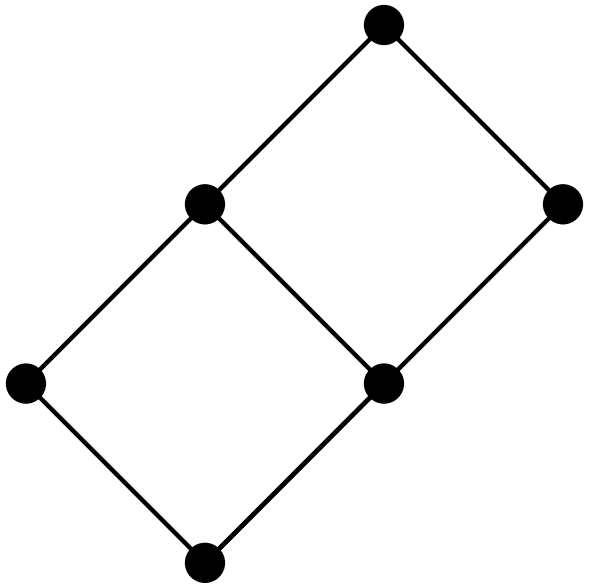}\hspace{2cm}\includegraphics[width=0.5\linewidth]{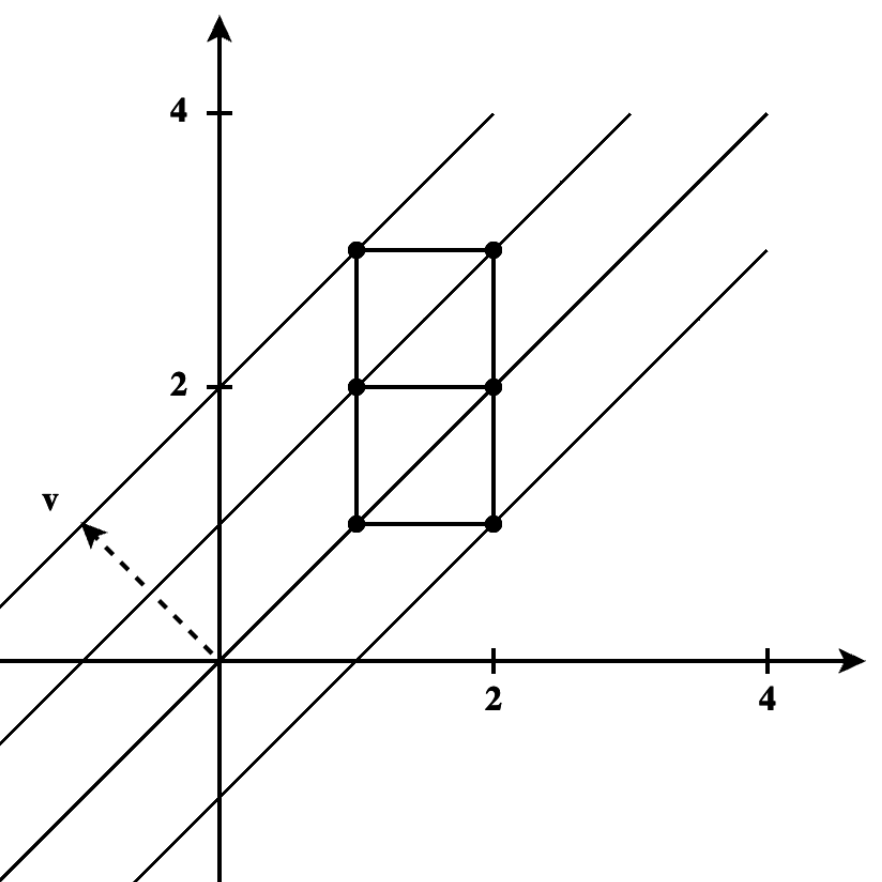}
    \caption{(\textsc{Left}) The product of chains poset $[2]\times[3]$. (\textsc{Right}) Its lattice projection, shown with the  toggling hyperplances for vector $v=(-1,1)$.}
    \label{3x2LatticeProjection}
\end{figure}

\begin{figure}[htbp]
    \centering
    \includegraphics[width=0.5\linewidth]{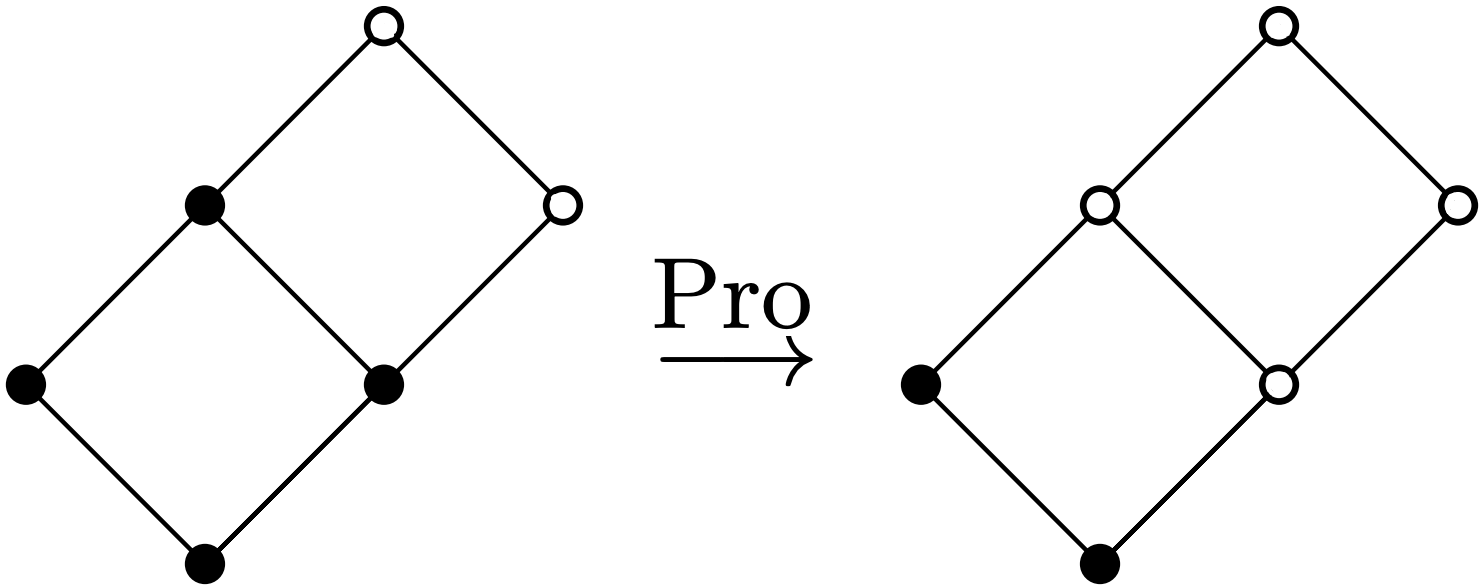}
    \caption{Promotion example.}
    \label{proex}
\end{figure}

Now, promotion on a poset $P$ with respect to a lattice projection $\pi$ in the direction $v$ is defined as the toggle product
$$\pro_{\pi,v}=\cdots T^{2}_{\pi,v}T^{1}_{\pi,v}T^{0}_{\pi,v}T^{-1}_{\pi,v}T^{-2}_{\pi,v}\cdots.$$
Note, this composition is in the reverse order of that in \cite{DilksPechenikStriker2017}; we use this convention so that $v$ points in the direction in which the toggling hyperplanes are traversed. The poset $[2]\times[3]:=\{(a,b)\in\Z^2:1\leq a\leq 2, 1\leq b\leq 3\}$ and its  two-dimensional lattice projection using the usual coordinatewise embedding into $\Z^2$ can be seen in Figure~\ref{3x2LatticeProjection}. When $v=(-1,-1)$, this action is the well-studied action of \emph{rowmotion}, which toggles all elements of $P$ from top to bottom in its Hasse diagram. When $v=(-1,1)$, this is \emph{(toggle) promotion}, which toggles the elements from left to right by column, as in \cite{StrikerWilliams2012} (see \cite[Remark 3.15]{DilksPechenikStriker2017}).  An example of the result of promotion can be seen in Figure \ref{proex}. The theorem \cite[Theorem 5.2]{StrikerWilliams2012} uses the toggle group to show that promotion and rowmotion have the same orbit structure on any ranked poset $P$; see also \cite[Theorem 3.5]{DilksPechenikStriker2017} for a similar statement in $n$ dimensions.

Promotion is an example of a toggle group element that is obtained by composing toggles according to particular structural decompositions of the poset. More general toggle actions can be constructed by choosing other collections and orders of toggles. In later sections, we will consider \emph{superpromotion}, a toggle action defined in \cite{StrikerWilliams2012} obtained from a particular sequence of such compositions.

\subsection{Homomesy and orthomesy}
\label{sec:homomesy}
Homomesy and orthomesy, introduced in \cite{propp_roby_homomesy_2015} and \cite{banaian_orbitmesy}, respectively, are dynamical properties determined by comparing average statistic values over orbits of actions to the global average.
Let $X$ be a finite set, $\Phi:X\to X$ a bijective action, and $\eta:X\to\mathbb R$ a statistic. We say that the triple $(X,\Phi,\eta)$ exhibits \emph{homomesy} if there exists a constant $c\in\R$ such that for every orbit $\mathcal O\subseteq X$,
$$\frac{1}{|\mathcal O|}\sum_{x\in\mathcal O}\eta(x)=c.$$
Thus, the global $\eta$-average is the same as the local $\eta$-average, i.e., the average value of $\eta$ is the same for every orbit of $\Phi$. This is an exceptionally strong property, as it suggests a uniform statistical behavior. See \cite{roby2016dac} for a survey on homomesy.

In many cases, homomesy does not hold, but many orbits are still well-behaved. Orthomesy \cite{banaian_orbitmesy} was defined to address this situation. If we have the same finite set $X$, bijective action $\Phi$, and statistic $\eta$, then a $\Phi$-orbit $\mathcal O\subseteq X$ exhibits \emph{orthomesy} with respect to $\eta$ if 
$$\frac{1}{|\mathcal{O}|}\sum_{x\in\mathcal O}\eta(x)=\frac{1}{|X|}\sum_{x\in X}\eta(x).$$ That is, the local $\eta$-average of an orthomesic orbit is equal to the global $\eta$-average.

Homomesy requires every orbit of the action to have the same average, whereas orthomesy only requires this equality for a particular orbit. Consequently, if $(X,\Phi,\eta)$ is homomesic, then every orbit is orthomesic with respect to $\eta$, but an action may contain orthomesic orbits without being homomesic.

In this paper, the finite set we will consider is the set of order ideals $J(P)$ of a finite poset $P$. An important statistic on $I\in J(P)$ is the cardinality function $\eta(I)=|I|$. The bijective actions we will consider are toggle group actions of  promotion, discussed in the prior section, and superpromotion, discussed in the next.

\section{Alternating sign matrices, the ASM poset, and superpromotion}
\label{sec:asm}
In this section, we give background on alternating sign matrices, the ASM poset, and superpromotion. Then in the next section, we state and prove our main results on ASMs.

\subsection{Alternating sign matrices}
An alternating sign matrix of order $n$ \cite{MillsRobbinsRumsey1983} is an $n\times n$ matrix that satisfies the following properties:
\begin{enumerate}
    \item all entries are in $\{-1,0,1\}$,
    \item all rows/columns sum to 1,
    \item the non-zero entries of the matrix alternate in sign along each row and each column.
\end{enumerate}
 These matrices arise naturally in combinatorics and statistical mechanics. 
 An example alternating sign matrix of order 4 can be seen below.
$$\mat{0&0&1&0 \\ 1&0&0&0 \\ 0&1&-1&1 \\ 0&0&1&0}$$
The simplest examples of alternating sign matrices are permutation matrices, which are precisely those ASMs containing no $-1$ entries. The number of $n\times n$ alternating sign matrices is given by the product
$$\text{ASM}(n)=\prod_{k=0}^{n-1}\frac{(3k+1)!}{(n+k)!}.$$ This was conjectured in \cite{MillsRobbinsRumsey1983} and proved independently in \cite{Zeilberger} and \cite{KuperbergASMpf}.

Beyond enumeration, ASMs admit several equivalent combinatorial models. In particular, ASMs are in bijection with objects such as monotone triangles, fully packed loop configurations, height function matrices, configurations of the six-vertex model of statistical mechanics, and order ideals of a certain poset~\cite{ProppManyFaces}. We next describe the order ideal interpretation.

\subsection{The tetrahedral poset}
\label{sec:tetra}
\begin{figure}[htbp]
    \centering
    \includegraphics[width=0.45\linewidth]{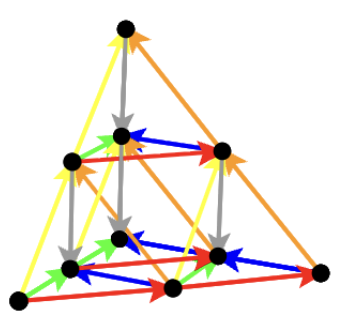}
    \caption{The tetrahedral poset $\text{Tet}_4$.}
    \label{fig:tet4}
\end{figure}

We first introduce the \emph{tetrahedral poset} $\text{Tet}_n$, which serves as an ambient structure for the ASM poset and TSSCPP poset, as shown in \cite{Striker2011}. The elements of this poset can be represented by certain points in $\mathbb R^3$.
Define
$$\text{Tet}_n=\left\{(i,j,k)\in\Z_{\geq0}^3:i+j+k\leq n-2\right\}\subset\mathbb R^3,$$
with partial order generated by the vectors 
$$\textcolor{gray}{(0,0,-1)},~~\textcolor{red}{(-1,1,0)},~~\textcolor{Dandelion}{(-1,0,1)},~~\textcolor{orange}{(0,-1,1)},~~\textcolor{blue}{(0,-1,0)},~~\textcolor{Green}{(-1,0,0)},$$  in that it is the transitive closure of the relations given by $y\geq x$ if their difference $y-x$ matches
one of those vectors. 
The paper \cite{Striker2011} studied all posets created by the transitive closure of any of the $2^6$ subsets of these generating vectors and showed that the posets whose order ideals are in bijection with ASMs and TSSCPPs  are two such tetrahedral subposets. 
Since the number of nonnegative integer solutions to $i+j+k\leq n-2$ is $\binom{n+1}{3}$, the poset $\text{Tet}_n$ has $\binom{n+1}{3}$ elements. An example is seen in Figure \ref{fig:tet4}, where the color coding matches the generating vector directions and the arrows point up in the partial order.

 \subsection{The ASM poset}
 We now describe a poset whose order ideals encode alternating sign matrices. This poset was first studied in \cite{ElkiesKuperbergLarsenPropp1991}; see also \cite{Striker2011,Striker2015ToggleGroupHomomesy}. Recall that a \emph{lattice} is a poset in which every pair of elements has a well-defined \emph{meet}, or greatest lower bound, and \emph{join}, or least upper bound. A lattice is \emph{distributive} if the meet and join operations distribute over one another. The \emph{fundamental theorem of finite distributive lattices} states that every finite distributive lattice is isomorphic to the lattice of order ideals $J(P)$ of some finite poset $P$; see \cite[Ch.~3]{StanleyEC1}. The set of alternating sign matrices of fixed order admits a distributive lattice structure, which leads to the definition of the ASM poset.

\begin{figure}[hbtp]
     \centering
     \includegraphics[width=0.45\linewidth]{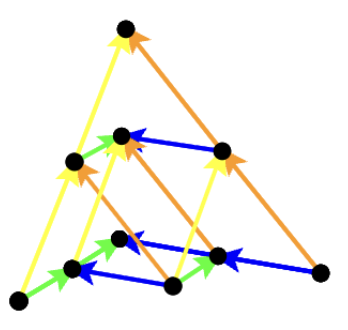}
     \caption{The ASM poset $A_4$.}
     \label{fig:A4}
 \end{figure}

 The ASM poset $A_n$ is a subposet of the tetrahedral poset $\text{Tet}_n$, discussed in Section~\ref{sec:tetra}. It has the same elements as $\text{Tet}_n$, but only four types of generating relations, corresponding to the covering relation vectors 
 $$\textcolor{Green}{(-1,0,0)},~~\textcolor{blue}{(0,-1,0)},~~\textcolor{orange}{(0,-1,1)},~~\textcolor{Dandelion}{(-1,0,1)}.$$  In other words, if $y$ and $x$ are elements in $A_n$, then $y$ covers $x$ if their difference $y-x$ matches
one of those vectors. 
The $k$-th \emph{layer} $A_{n,k}$ of the ASM poset $A_n$ will be the collection of points $\{(x,y,z):z=k-1\}$.
 The order ideals of $A_n$ are in bijection with alternating sign matrices of order $n$. See Figure \ref{fig:A4} for an example of this poset when $n=4$. 
 
\begin{figure}[htbp]
     \centering
     \includegraphics[width=0.7\linewidth]{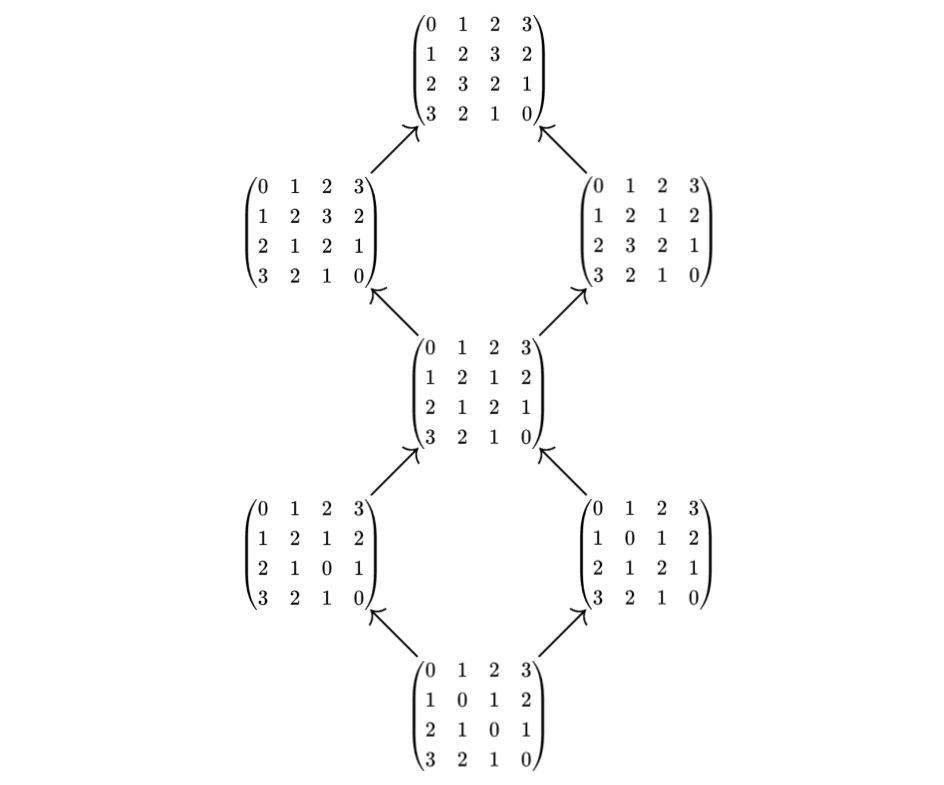}
     \caption{The poset of height functions in bijection with $3\times3$ alternating sign matrices.}
     \label{4x4HeightFunctionsPoset}
 \end{figure}

 One way to describe this bijection is through height function matrices. We briefly describe the bijection here; see, for instance, \cite[Prop.~3.5]{Striker2015ToggleGroupHomomesy} for details and proof. Given an $n\times n$ alternating sign matrix $A=(a_{ij})$, its corresponding $(n+1)\times(n+1)$ height function matrix $H=(h_{ij})$ is defined by
 $$h_{ij}=i+j-2\sum_{i'\leq i,j'\leq j}a_{i'j'}.$$ 
 In Figure \ref{4x4HeightFunctionsPoset}, we can see the poset formed from the $4\times 4$ height functions with componentwise comparison order. 
 
\begin{figure}[hbtp]
    \centering
    \includegraphics[width=0.6\linewidth,trim = {0, 2cm, 0, 2cm},clip]{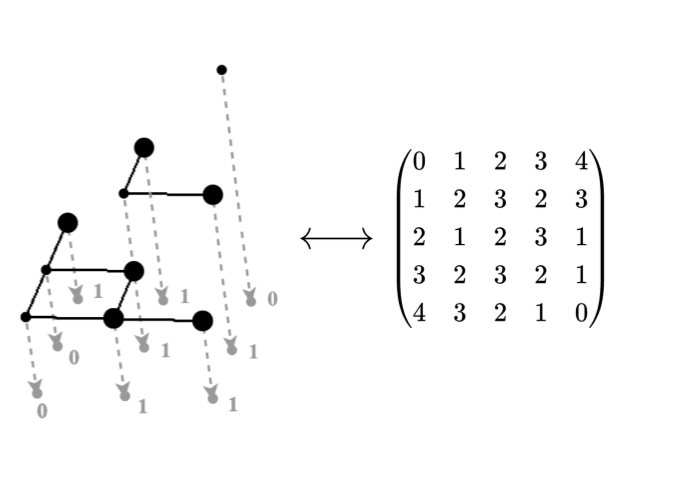}
    \caption{ASM order ideal to height function example.}
    \label{OrderIdealToHeightFunction}
\end{figure}

  The internal entries of the height function matrices can be arranged according to the structure of $A_n$. An example is illustrated in Figure \ref{OrderIdealToHeightFunction}. The layers of the ASM poset are aligned into columns in which the $k$-th layer is translated by $(k-1,k-1,0)$. The number of elements of the order ideal in each column is recorded, giving a square array of numbers. Multiplying these numbers by two, padding with zeros, and adding the minimal $(n+1)\times(n+1)$ height function gives the order ideal's corresponding height function matrix. Consequently, the order ideals of the ASM poset $A_n$ provide a convenient poset-theoretic model for alternating sign matrices. 

 The ASM poset $A_n$ possesses some useful symmetry properties. Of particular importance to us is its self-duality. Recall that the dual of a poset $P$, denoted $P^*$, is obtained by reversing all of its order relations. A poset is called self-dual if it is isomorphic to its dual.

 The Hasse diagram of $A_n$ has the shape of a tetrahedron with four distinguished vertices. Two of these vertices, points $(0,0,0)$ and $(0,0,n-2)$, are maximal, while the other two, $(n-2,0,0)$ and $(0,n-2,0)$, are minimal. The symmetries of this structure give rise to isomorphisms between $A_n$ and its dual. In particular, these symmetries will be important later when studying the relationship between toggle actions and their corresponding dual actions.
 
\subsection{Superpromotion}
\begin{figure}
    \centering
    \includegraphics[width=0.45\linewidth]{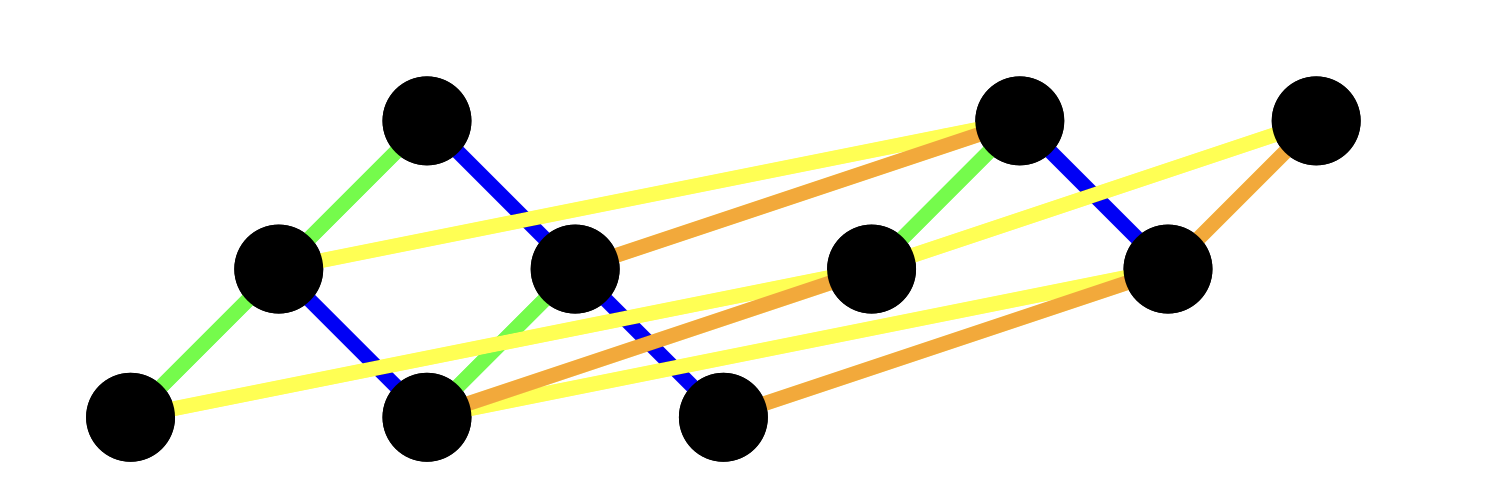}
    \caption{Superpromotion on $A_4$ follows toggles by columns from left to right using this depiction.}
    \label{ASM_Depiction}
\end{figure}

The toggle action that serves as our central focus on the ASM poset is superpromotion, defined in \cite[Sec.~8.3]{StrikerWilliams2012}. This operator is defined by utilizing the layered structure of the ASM poset and performing promotion within each layer. 
For each layer $A_{n,k}=\{(x,y,z):z=k-1\}$, define its planar lattice projection:
$$\pi_k:A_{n,k}\to\Z^2,~~(x,y,z)\mapsto(-y,-x).$$ 
Promotion on the $k$-th layer will be defined as promotion on $A_{n,k}$ with projection $\pi_k$ and direction $(-1,1)$. This leads us to superpromotion on $A_n$, where we consider each $\pro_{\pi_{i},(-1,1)}$ as an action on the full $A_n$ poset:
$$\spro=\pro_{\pi_{n-1},(-1,1)}\circ\cdots\circ\pro_{\pi_2,(-1,1)}\circ\pro_{\pi_1,(-1,1)}.$$
Informally, superpromotion first toggles the elements of the largest layer left to right by column, then the next largest layer, etc. See Figure \ref{ASM_Depiction}.

\section{Orthomesy of superpromotion in the ASM poset}
\label{sec:ASM_results}
We now investigate the structure and behavior of the superpromotion action on the ASM poset. The goal is to understand how this action interacts with the properties of the poset. In particular, we examine the orbit structure induced by superpromotion with special emphasis on the orbits that contain a pair of dual complement elements. We furthermore enumerate orbits of size two. 

\subsection{Dual complement orthomesy}
\label{sec:dual_comp}

The ASM poset $A_n$ is self-dual and has an order-reversing involution 
$\varphi:A_n\to A^*_n$
to its dual, given by $\varphi(x,y,z)=(z,n-2-x-y-z,x)$. Using $\varphi$, we define an involution $\omega:J(A_n)\to J(A_n)$
by
$\omega(I)=\varphi(A_n\setminus I)$.
Since the complement of an order ideal is an order filter and $\varphi$ reverses the order, $\omega(I)$ is again an order ideal. We refer to $\omega(I)$ as the \emph{dual complement} of $I$.

The dual complement reverses the action of superpromotion.
\begin{theorem}\label{thm:commute}
    For an order ideal $I$, $(\spro^{-1}\circ ~\omega)(I)=(\omega\circ\spro)(I)$.
\end{theorem}
\begin{proof}
   The action $\spro^{-1}$ is the same as toggling the elements of $A_n$ in reverse order. Because toggles between elements not in a covering relation commute, two actions on a poset are equal if for every pair of elements in a covering relation, the relative order of their toggles is preserved. For any pair of elements in $A_n$ in a covering relation, their relative superpromotion toggle order is swapped when considering the action $$\omega\circ\spro\circ~\omega.$$
   Thus, $\omega\circ\spro\circ~\omega=\spro^{-1}$. Then, since $\omega$ is an involution, we have $$\omega\circ\spro=\spro^{-1}\circ~\omega.$$ That is, the following diagram commutes.
\begin{center}
    \centering
\includegraphics[width=0.4\linewidth]{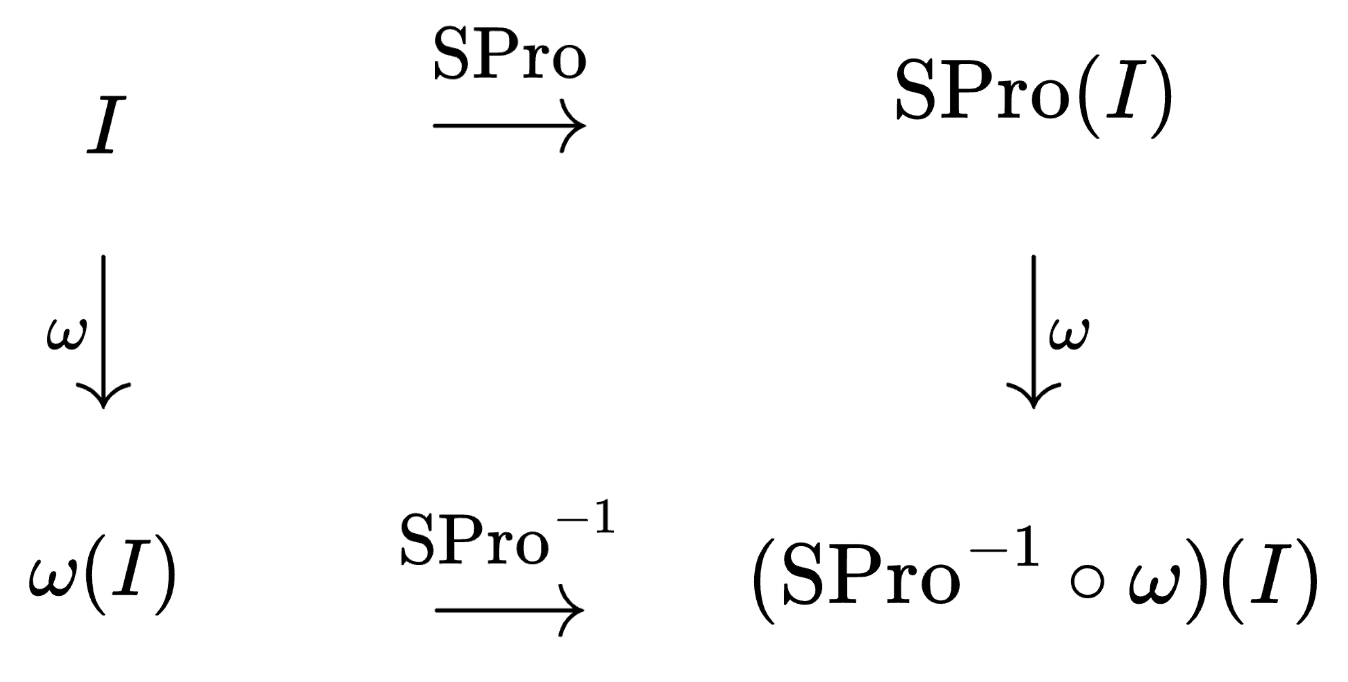}
  \end{center}  
\end{proof}
\begin{corollary}
\label{cor:dual_comp}
    Any $\spro$ orbit of $A_n$ that contains a pair of dual complement order ideals exhibits orthomesy with local average cardinality 
    $$\frac12|A_n|=\frac12\binom{n+1}{3}.$$
\end{corollary}
\begin{proof}
Since $A_n$ has an order-reversing involution, the global average cardinality of an order ideal is $\frac12|A_n|$.
    The set $J(A_n)$ is closed under the operation $\omega$. If $I_0\in J(A_n)$ is an order ideal that is fixed under $\omega$, then $|I_0|=\frac12|A_n|$. If an orbit contains $I_0$, then by Theorem \ref{thm:commute}: 
    $$\spro(I_0)=\omega(\spro^{-1}(\omega(I_0))).$$
    Order ideals are paired up with their dual complements, which are of equal steps away from $I_0$. These pairings will have cardinalities adding to $|A_n|$. With this mirroring property, we have that the orbit that contains $I_0$ will have average cardinality $\frac12|A_n|$. 
   
    If we have two order ideals $I$ and $\omega(I)$ that are not equal, they are either in the same orbit or in different orbits. If they are in the same orbit, we get the dual complement mirroring property again centered around $I$ and $\omega(I)$. In the case that $I$ and $\omega(I)$ are in different orbits, the pairing guarantees that 
    $$\bigg(\frac1{|\mathcal O_I|}\sum_{x\in\mathcal O_I}|x|\bigg)+\bigg(\frac{1}{|\mathcal O_{\omega(I)}|}\sum_{x\in\mathcal O_{\omega(I)}}|x|\bigg)=|A_n|,$$
    so the orbits that have dual complement order ideals together have average cardinality that matches the global average.
\end{proof}
We have computed that for $n\leq6$ the average cardinality of every $\spro$-orbit is equal to 
$\frac12|A_n|,$ but for $n=7$, this no longer holds: while $10,383$ orbits of size $19$ and all $55$ orbits of size $57$ have average order ideal cardinality equal to $28$, there are $944$ orbits of size $19$ that have average order ideal cardinality different from $28$. 
So the cardinality of an order ideal under superpromotion on the ASM poset does not exhibit homomesy in general; it would be interesting to classify the orthomesic orbits.

\begin{figure}[htbp]
    \centering
    \includegraphics[width=0.7\linewidth]{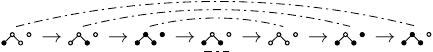}
    \caption{Orbit of $A_3$ under $\spro$ with dual-complement pairings.}
    \label{A3}
\end{figure}

\begin{figure}[htbp]
    \centering
    \includegraphics[width=1.05\linewidth]{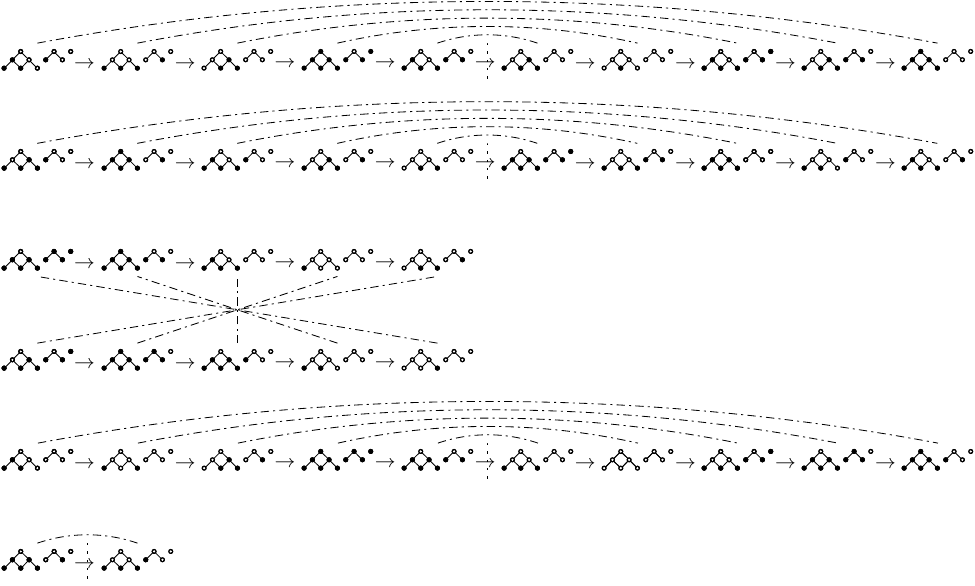}
    \caption{Orbits of $A_4$ under $\spro$ with dual-complement pairings.}
    \label{A4}
\end{figure}

Two examples of $\spro$ orbits are shown in Figure \ref{A3} and Figure \ref{A4} along with the natural pairings (order ideals are displayed by the layers of the ASM poset as in Figure \ref{ASM_Depiction}, omitting the covering relations between layers for visual clarity). In Figure \ref{A3}, we  see an order ideal with cardinality $\frac12|A_n|$ that is fixed under $\omega$. In Figure \ref{A4}, lines 3 and 4, we  see examples of dual complement order ideals that are not in the same orbit.

The simplest superpromotion orbit that exhibits orthomesy is the orbit that contains the empty order ideal, which was shown in \cite[Sec.~8.3]{StrikerWilliams2012} to have size $3n-2$. Examples can be seen in Figure \ref{A3} and in the second-to-last orbit in Figure \ref{A4}. 

\begin{corollary}
        The $\spro$ orbit of $A_n$ containing the empty order ideal exhibits orthomesy with  average cardinality 
    $\frac12|A_{n}|=\frac12\binom{n+1}{3}.$
\end{corollary}
\begin{proof}
Toggling backwards from the empty order ideal using $\spro^{-1}$ builds up the rows, rank by rank, until we reach the full order ideal. The empty and full order ideals are dual complements, and thus, by Corollary~\ref{cor:dual_comp}, the orbit is orthomesic.
\end{proof}

\subsection{Order-two superpromotion orbits and bijection} In this section, we construct and enumerate orbits of size two in $A_{2n}$. This yields another collection of orthomesic orbits.

\begin{figure}[htbp]
    \centering
    \includegraphics[width=0.5\linewidth]{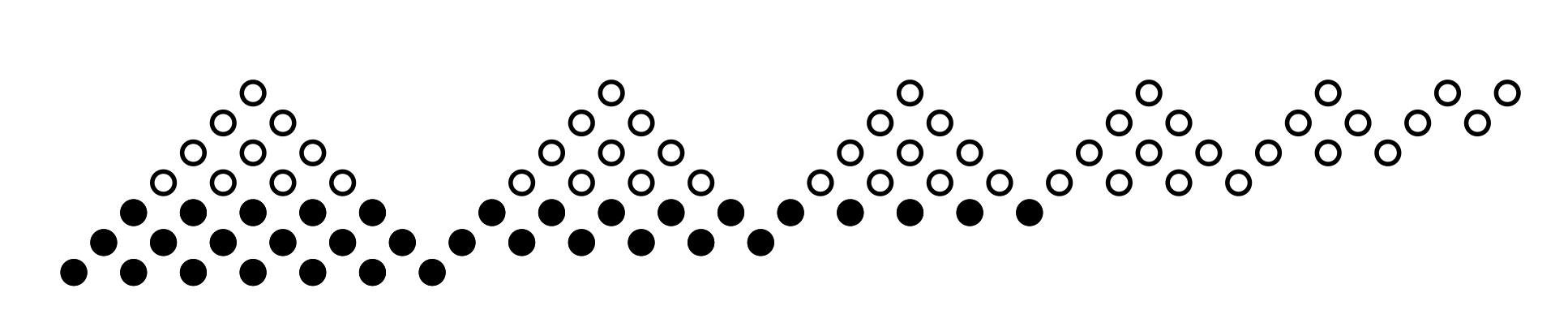}
    \caption{$A_8$ lower half order ideal.}
    \label{A8LHI}
\end{figure}

Row $k$ will indicate the row of incomparable elements that are $k-1$ covering relations above the minimal elements of the poset, or equivalently, the elements
$$\{(x,y,z):x+y=2n-k-1\}.$$ 
Call the order ideal of $A_{2n}$ that contains only elements of row 1 up to and including row $n-1$ the \emph{lower half ideal} of that poset. An example of this can be seen in Figure \ref{A8LHI}.  

We begin with two copies of the lower half ideal and add the elements of the middle row (row $n$) in the first layer to the first order ideal. We then toggle the first layer (but do not remove any elements of the lower half ideal), keeping track of the elements in row $n-1$ that must be covered in order to prevent them from being toggled out. We assign elements from row $n$ of the next layer to the first order ideal and assign the remaining elements of row $n$ to the second order ideal so that every element of row $n-1$ that would otherwise be toggled out in either order ideal is covered.

The only layer in which every other element of row $n$ may be included is layer $n$. In all preceding layers, such a configuration would prevent the construction from proceeding correctly for some layer. We repeat this process, beginning with the first layer and continuing onward until layer $n$.

\begin{figure}[htbp]
    \centering
    \includegraphics[width=0.9\linewidth]{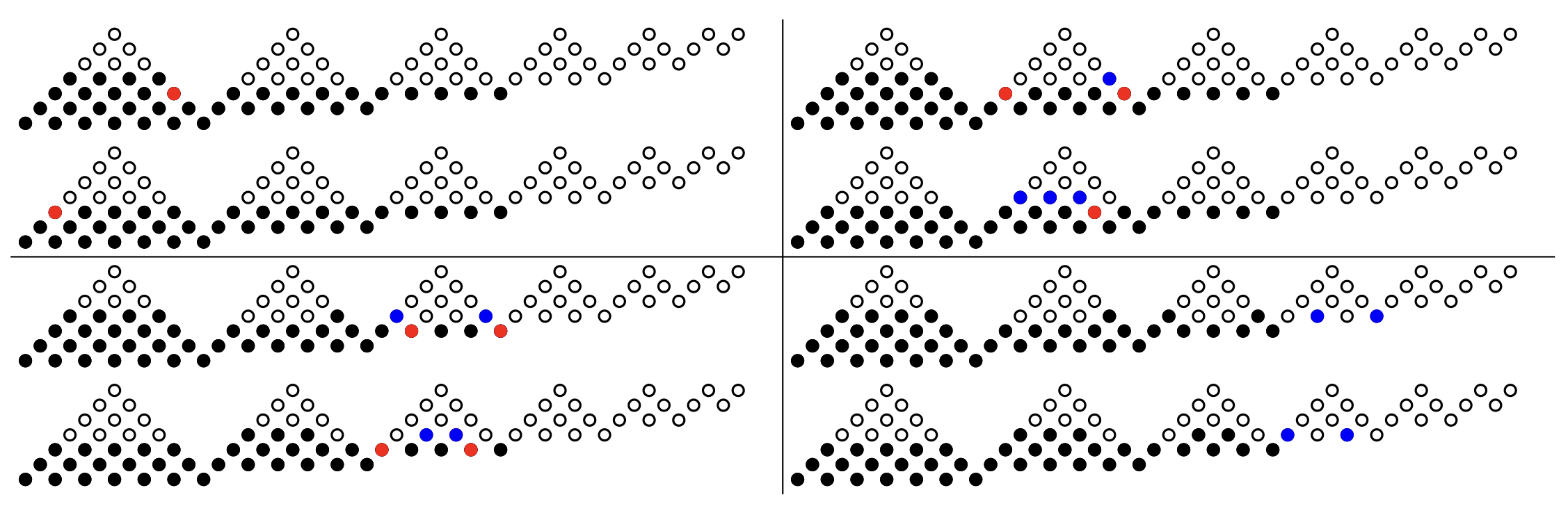}
    \caption{$A_{2n}$ order-two $\spro$ orbit generating algorithm example.}
    \label{AAlg}
\end{figure}

Furthermore, suppose that superpromotion is applied to an order ideal that is missing an element of the lower half ideal. Since these missing elements have lower rank, they must eventually be toggled back into the order ideal somewhere along the superpromotion orbit in order for the orbit to return to its initial state. They must subsequently be removed again. This behavior disrupts the alternating membership pattern of the elements in row $n$, thereby forcing the orbit to have length greater than two. These observations motivate the following lemma:

\begin{lemma}
    Every order-two $\spro$ orbit of $A_{2n}$ is constructed by the algorithm above.
\end{lemma}
An example of this order-two orbit generating algorithm can be seen in Figure \ref{AAlg}. These order ideals are again illustrated layer by layer, now with covering relations omitted. The red elements are the elements that need to be covered to avoid removal, and some of the blue elements are those that covered the red elements from the previous layer. 

By this construction, the elements from row 1 up to row $n-1$ will remain in the order ideal, and each element of row $n$ will either be toggled in or out from superpromotion. It is by this alternation that no elements from the row $n+1$ can be added. Because there are exactly the same number of elements above row $n$ as below and each row $n$ element is included in only one of the two order ideals in the orbit, the total cardinality is $|A_{2n}|$, making these orbits orthomesic. 

\begin{corollary}
        The order-two $\spro$ orbits of $A_{2n}$ exhibit orthomesy with  average cardinality 
    $$\frac12|A_{2n}|=\frac12\binom{2n+1}{3}.$$
\end{corollary}

\begin{figure}[htbp]
    \centering
    \includegraphics[width=0.8\linewidth]{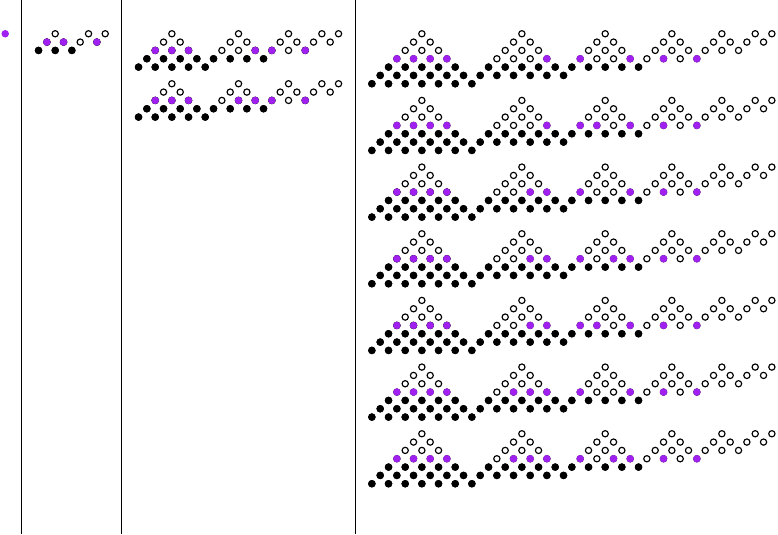}
    \caption{Order-two SPro orbit representatives for $A_2$, $A_4$, $A_6$, and $A_8$.}
    \label{2orbitsA}
\end{figure}

These order ideals can be encoded by a length $n^2$ binary string split into $n$ sections where section $k$ corresponds to the membership of the elements in layer $k$, row $n$. For example, the final order ideal in Figure \ref{AAlg} that contains the row four elements in the first layer would be encoded as $1111-0001-1001-0101$. To use these binary strings to generate these order ideals instead, we start with a section of all ones followed by a section with at least one zero that has the ones justified to the right. To generate the later sections:
\begin{itemize}
    \item Every section ends with a one.
    \item The first number in each section alternates.
    \item Only the last section can alternate $...0101$.
    \item `10' in a section indicates that the digits in the next section in the same position cannot be `00'.
    \item `01' in a section indicates that the digits in the next section in the same position cannot be `11'.
\end{itemize}
The order-two orbits from $A_{2n}$, represented by the order ideal that contains row $n$ elements of the first layer are shown in Figure \ref{2orbitsA} for $n=1,2,3,4$.

The binary string encodings possess a simple structural property that will be fundamental to the construction of the bijection. We begin by establishing this property.
\begin{lemma}\label{kBlocks}
    For a binary string encoding of an order-two superpromotion $A_{2n}$ orbit defined above, section $k$ has $k$ blocks of ones or zeros.
\end{lemma}
\begin{proof}
    Section one is all ones, and thus has one block. The maximum number of blocks a section can have is $n$ (alternating digits). Since every section ends with a one, the sections that start with one have an odd number of blocks and the sections that start with zero have an even number of blocks. Consequently, the parity of the number of blocks in a section alternates. The number of blocks in a section cannot be less than the number of blocks from the previous section due to the weak increase of the number of row $n-1$ elements that need to be covered. Thus, the number of blocks is strictly increasing from section to section. Since there are $n$ sections, there must be an increase of one block per section.
\end{proof}
\begin{definition}
    An \emph{order $n$ monotone triangle} is a triangular array of integers:
    $$\begin{matrix}

&&&a_{1,1}
\\&&a_{2,1}&&a_{2,2}
\\&&&\vdots
\\1&&2&&\cdots&&n

\end{matrix}$$
such that the rows are strictly increasing left to right, and there is a weak increase along the northeast and southeast diagonals. That is, the following inequalities are satisfied:
$$\nearrow:\blacksquare\leq\blacksquare,\;\;\;\;\;\longrightarrow:\blacksquare<\blacksquare,\;\;\;\;\;\searrow:\blacksquare\leq\blacksquare.$$
\end{definition}
Order $n$ monotone triangles are known to be in bijection with  $n\times n$ alternating sign matrices; see for instance \cite{ProppManyFaces}. The bijection is as follows:
Given an order $n$ alternating sign matrix, compute its cumulative column sum matrix. Then, record the positions of the ones in each row.
$$\begin{pmatrix}
    0&1&0&0\\0&0&1&0\\1&-1&0&1\\0&1&0&0
\end{pmatrix}\Longleftrightarrow \begin{pmatrix}
    0&1&0&0\\0&1&1&0\\1&0&1&1\\1&1&1&1
\end{pmatrix}\Longleftrightarrow\begin{matrix}
    &&&2
\\&&2&&3
\\&1&&3&&4
\\1&&2&&3&&4
\end{matrix}$$

\begin{figure}[htbp]
    \centering
    \includegraphics[width=0.6\linewidth]{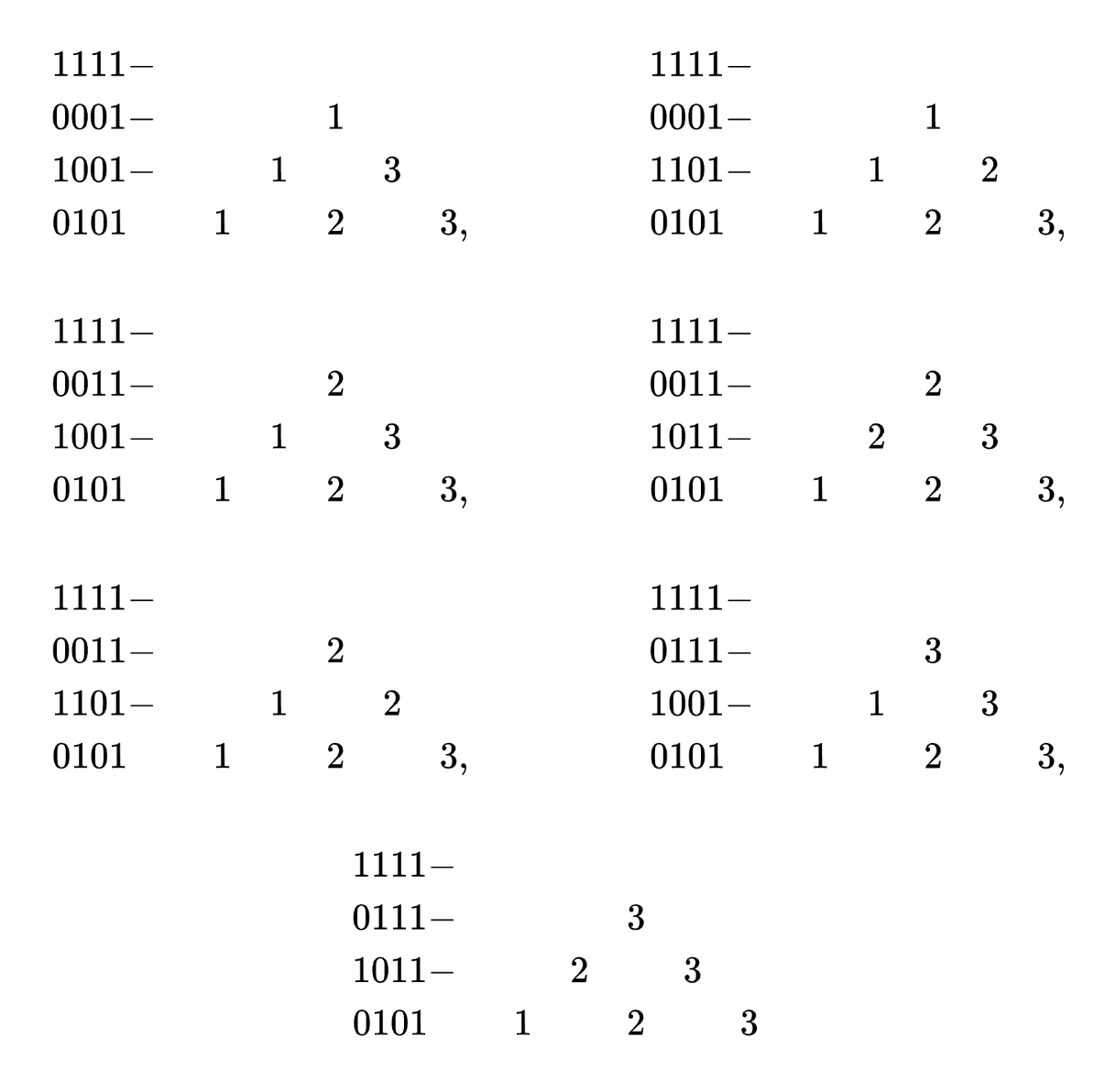}
    \caption{The order three monotone triangles and their corresponding binary string encodings.}
    \label{TrianglesToStrings}
\end{figure}

The structure of the ASM binary string encodings closely parallels that of monotone triangles. The second section determines the top row of a monotone triangle, and each subsequent section determines the next row. This correspondence extends to a bijection, as shown in the following theorem.
\begin{theorem}
\label{thm:order2_ASM}
    There exists a bijection between the order-two $\spro$ orbits of $A_{2n+2}$ and the alternating sign matrices of order $n$. 
\end{theorem}
\begin{proof}
    To prove the result, we construct a bijection between ASM binary string encodings of length $(n+1)^2$ and order $n$ monotone triangles.
    
Given an ASM binary string encoding of length $(n+1)^2$, the $k$-th section corresponds to the $(k-1)$-st row of the monotone triangle, for $2\leq k\leq n+1$. The length of the last $j$ blocks corresponds to the $j$-th number in the row. This process continues until only the left-justified padding block remains. Consequently, every row of the resulting triangle is strictly increasing.

It remains to verify the diagonal inequalities. Since every section of the binary string encoding ends with a one, the conditions that a `01' in one section cannot be followed by `11' in the same position of the next section, and that a `10' cannot be followed by `00', imply that for every $m$, the combined length of the last $m$ blocks of a section is at least the combined length of the last $m$ blocks in the following section. This is precisely the condition that entries weakly increase along the southwest to northeast diagonals of the monotone triangle. Also, from Lemma \ref{kBlocks}, we have that the substrings to the right of the first $m$ blocks are weakly increasing along sections. This is exactly the condition that entries weakly increase along the northwest to southeast diagonals. 

Conversely, given an order $n$ monotone triangle, begin with an initial section consisting of $n+1$ consecutive ones. The $k$-th row of the triangle determines the $(k+1)$-st section of the binary string. For each $\ell$, the $\ell$-th entry of the row is encoded as the length of the last $\ell$ blocks of the corresponding section. Since the first entry of every row is at least one, each section necessarily ends with a one. Furthermore, because the parity of the row length alternates, the first digit of each section alternates as required. Finally, the weak increase along the southwest to northeast and northwest to southeast diagonals of the monotone triangle guarantees that the lengths of these right substrings are nested appropriately from one section to the next, which is exactly equivalent to the `01' and `10' conditions. Thus, every monotone triangle determines a unique valid binary string encoding. 
\end{proof}
An example using the monotone triangle from above is given below:
$$\begin{matrix}
    11111-\\00011-\\11011-\\01001-\\10101\,\,\,\,\,
\end{matrix}~~\Longleftrightarrow\begin{matrix}
   \\ &&&2
\\&&2&&3
\\&1&&3&&4
\\1&&2&&3&&4
\end{matrix}$$
In Figure \ref{TrianglesToStrings}, we can also see the order three monotone triangles that correspond row-by-row to each of the seven length sixteen binary string encodings.

\section{Totally symmetric self-complementary plane partitions, the TSSCPP poset, and promotion}
\label{sec:TSSCPP}
In this section, we first give background on totally symmetric self-complementary plane partitions and the TSSCPP poset. Then, we state and prove our main result on TSSCPP promotion orbits of size two.

\subsection{Totally symmetric self-complementary plane partitions}
\label{sec:tsscpp_def}
\begin{figure}[htbp]
    \centering
    \includegraphics[width=0.45\linewidth]{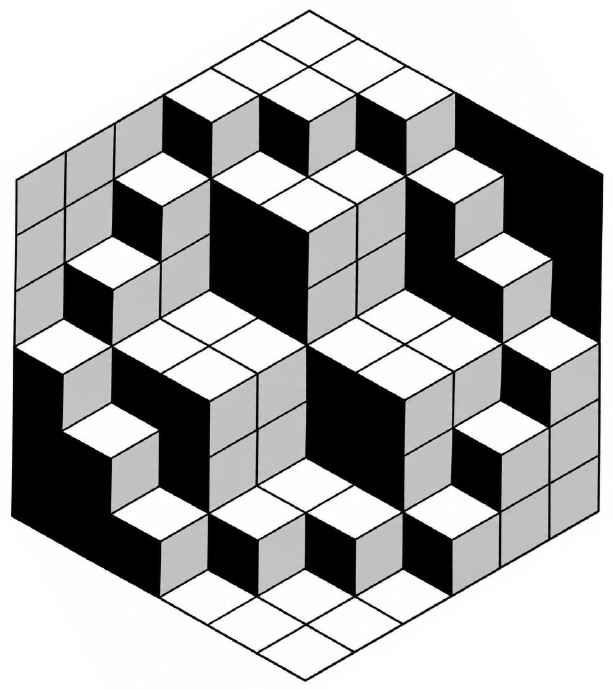}
    \caption{A TSSCPP in a $6\times6\times6$ box.}
    \label{TSSCPPEx}
\end{figure}

A \emph{plane partition} is a two-dimensional array of positive integers $\Pi_{i,j}$ that is weakly decreasing in both indices. This can be thought of as an order ideal of a product of three chains. We can also think of this as unit cubes stacked in a box that are justified to a corner. Using this definition, we can identify the corner to which the cubes are justified as the origin and associate with each unit box a coordinate in $\Z^3_{\geq0}$. Using these coordinates we can define what it means for a plane partition to be totally symmetric and self-complementary (see \cite{MillsRobbinsRumsey1986}).
\begin{definition}
    A plane partition $\Pi$ is called \emph{totally symmetric} if  $(i,j,k)\in\Pi$ implies that any permutation of $(i,j,k)$ is also included in $\Pi$. A plane partition $\Pi$ is called \emph{self-complementary} inside a $2n\times 2n\times 2n$ box if it is equal to its complement with respect to the box, meaning that $(i,j,k)\in\Pi$ if and only if $(2n-1-i,2n-1-j,2n-1-k)\notin\Pi$. 
    A \emph{totally symmetric self-complementary plane partition} (TSSCPP) in a $2n\times2n\times2n$ box is a plane partition that is both totally symmetric and self-complementary. 
\end{definition}
See Figure \ref{TSSCPPEx} for an example.
\subsection{The TSSCPP poset}
\label{sec:tsscppposet}
\begin{figure}[htbp]
    \centering
    \includegraphics[width=0.45\linewidth]{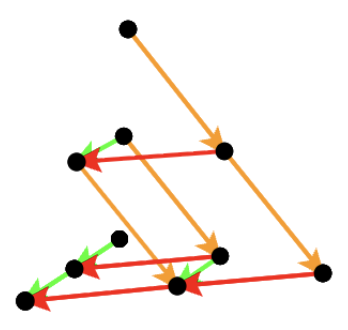}
    \caption{The TSSCPP poset $T_4$.}
    \label{T4}
\end{figure}

In a similar manner as with alternating sign matrices, TSSCPPs are also in bijection with order ideals of a subposet of the tetrahedral poset  discussed in Section~\ref{sec:tetra} (see \cite[Section 5]{Striker2011} and \cite[Section 8.4]{StrikerWilliams2012}). More specifically, TSSCPPs in a $2n\times2n\times2n$ box are in bijection with order ideals of a poset called the TSSCPP poset. We will denote this poset $T_n$ and define it to be the dual of the poset with elements from the tetrahedral poset $\text{Tet}_n$ with covering relation vectors 
$$\textcolor{red}{(-1,1,0)},~~\textcolor{orange}{(0,-1,1)},~~\textcolor{Green}{(-1,0,0)}.$$ Since we are taking the dual of the tetrahedral subposet, we say if $y$ and $x$ are elements in $T_n$, then $y$ is covered by $x$ whenever their difference $y-x$ matches
one of those vectors. 
We can see an example of $T_4$ in Figure \ref{T4}. We use the dual for the sake of similarity with the ASM poset, so that in each case, the poset is composed of the same triangular layers; the only difference is how the layers are connected. See Figure~\ref{TSSCPP_Depiction}.

\subsection{Order-two promotion orbits and bijection}
Recall the discussion of toggle promotion from Section~\ref{sec:lattice}. Promotion on the TSSCPP poset $T_n$ as defined (in different language) in \cite{StrikerWilliams2012} is $\pro_{\pi,(-1,1)}$ with respect to the two-dimensional lattice projection $$\pi:T_n\to\Z^2,~~(x,y,z)\mapsto(-y-2z,-n+2+x+y+z).$$
Rather than using the toggle order of the hyperplanes from $\pro_{\pi,(-1,1)}$, we obtain a layer-by-layer toggle order similar to superpromotion on the ASM poset. Layer $k$ of the TSSCPP poset $T_n$, which we denote as $T_{n,k}$, is the collection of elements $\{(x,y,z):z=k-1\}$. For the layer $T_{n,k}$, define its lattice projection as
$$\rho_k:T_{n,k}\to\Z^2,~~(x,y,z)\mapsto(-y,-n+2+x+y+z).$$
Then, we have the following lemma, which says that promotion on the TSSCPP poset equals the action of toggling each layer from left to right, beginning with the largest layer.     The proof is by commutativity of toggles corresponding to poset elements that do not share a covering relation.
\begin{lemma}
\label{lem:TSSCPPpro}
    $\pro_{\pi,(-1,1)}$ on $T_n$ is equivalent to 
$$\pro_{\rho_{n-1},(-1,1)}\circ\cdots\circ\pro_{\rho_{2},(-1,1)}\circ\pro_{\rho_{1},(-1,1)}.$$
\end{lemma}

\begin{figure}[htbp]
    \centering
    \includegraphics[width=0.45\linewidth]{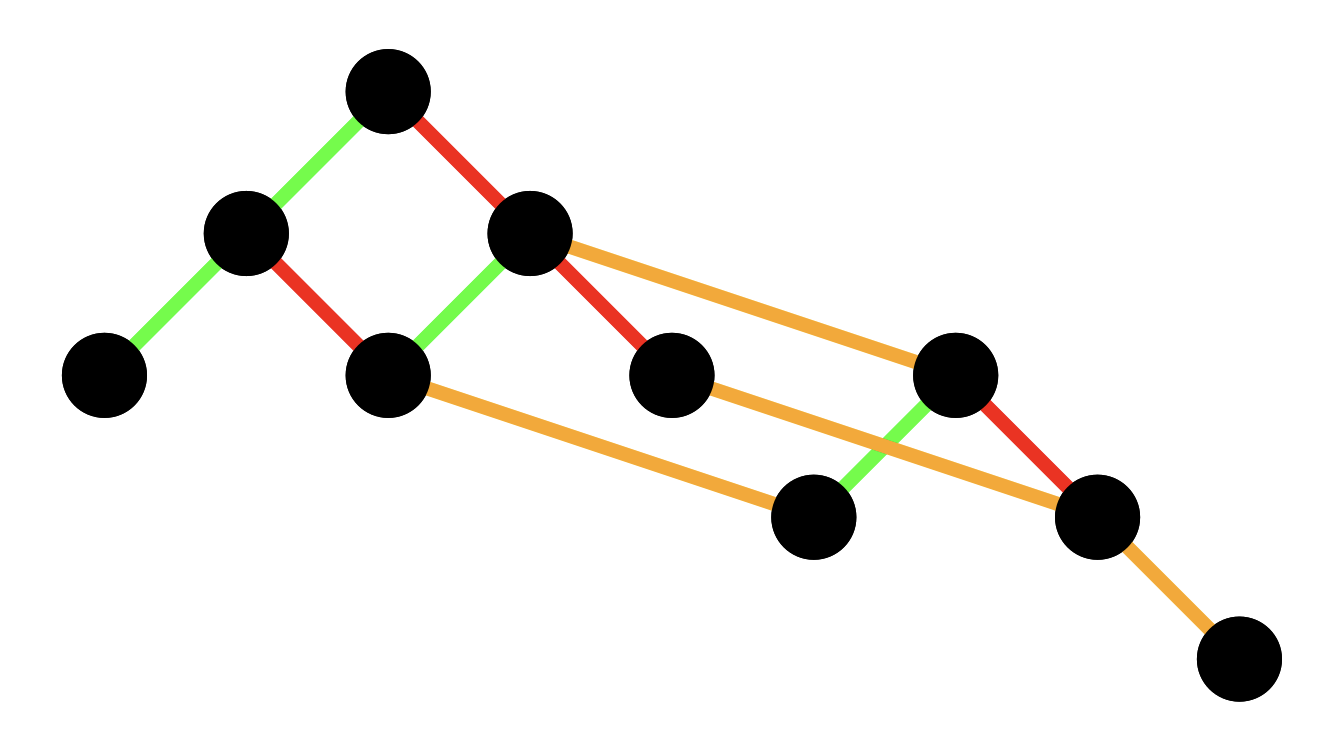}
    \caption{Promotion on $T_4$ follows toggles by columns from left to right using this depiction.}
    \label{TSSCPP_Depiction}
\end{figure}

Thus, promotion on the TSSCPP poset toggles elements across layers in a similar fashion to superpromotion on the ASM poset. See Figure \ref{TSSCPP_Depiction}. 
 
 Promotion on the TSSCPP poset does not exhibit homomesy in general and does not seem to have any notable class of orthomesic orbits; homomesy and orthomesy fail already for  $T_4$ where the global average is approximately $4.45$ while the orbit averages are all in $\{4, 4.5, 4.6, 5\}$. However, its order-two orbit structure displays familiar properties. We will show that the order-two promotion orbits of $T_{2n+2}$ are in bijection with order $n$ magog triangles, and therefore, TSSCPPs in a $2n\times2n\times2n$ box. This additionally implies that these orbits and the order-two superpromotion orbits of $A_{2n+2}$ are equinumerous. 

\begin{figure}[htbp]
    \centering
    \includegraphics[width=0.5\linewidth,trim = {0, 1cm, 0, 1cm},clip]{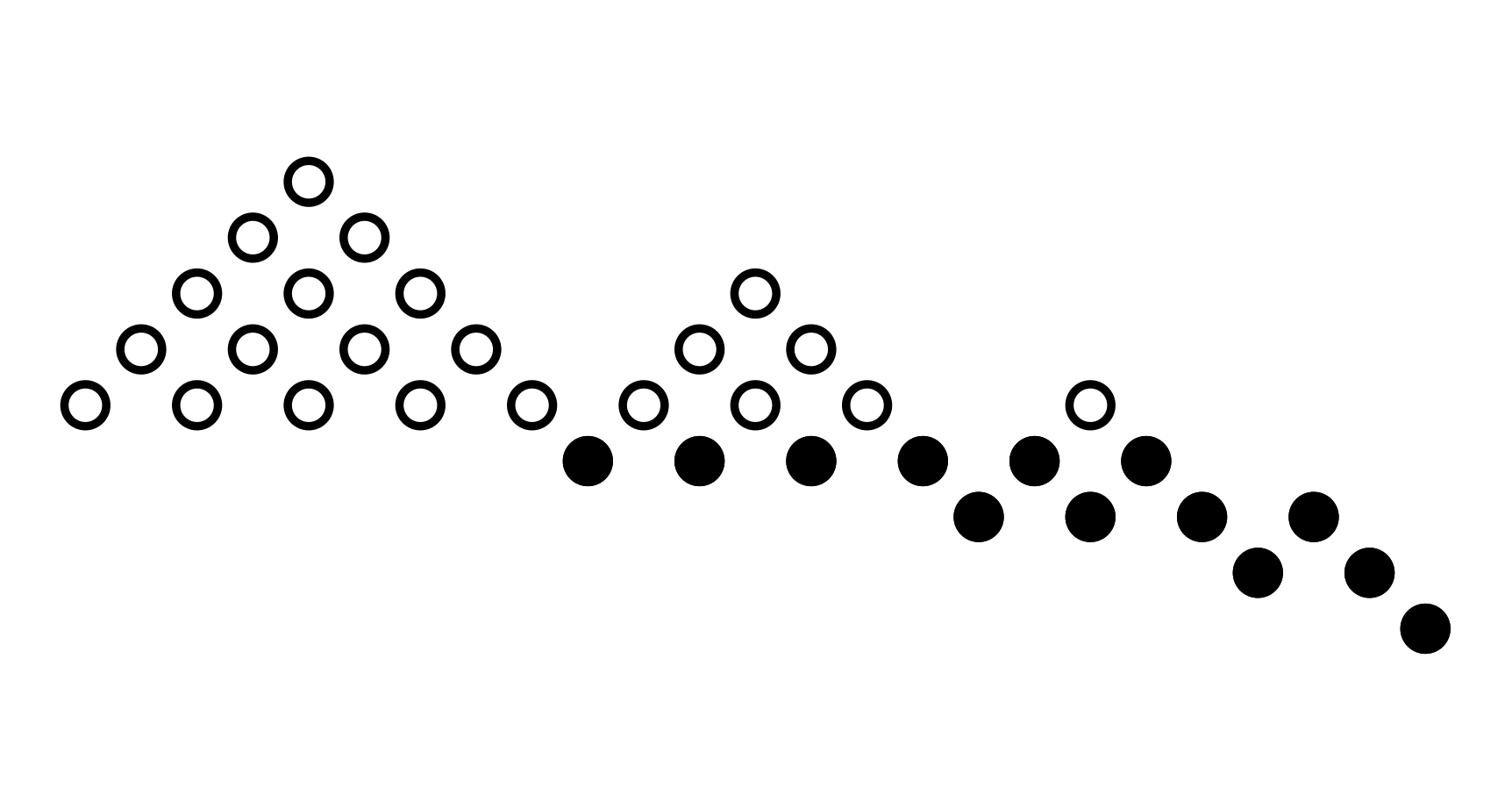}
    \caption{$T_6$ lower half ideal. }
    \label{T6LowerHalfIdeal}
\end{figure}

As with the order-two superpromotion orbits of the ASM poset, we will introduce an algorithm for generating the order-two promotion orbits of the TSSCPP posets $T_{2n}$. Again, we will define a lower half ideal. The minimal elements of the layer $m$ subposet are of row $2n-m$ and the rest of the elements in that layer are of row $2n-m$ plus the length of any saturated chain from that element to a row $2n-m$ element. 
The lower half ideal of the TSSCPP poset $T_{2n}$ will be defined as the elements of row $1$ up to and including row $2n-2$. We can see an example of this in Figure \ref{T6LowerHalfIdeal} organized in the same way as Figure \ref{TSSCPP_Depiction} (we omit the poset covering relations for clarity). 

\begin{figure}[htbp]
    \centering
    \includegraphics[width=0.9\linewidth]{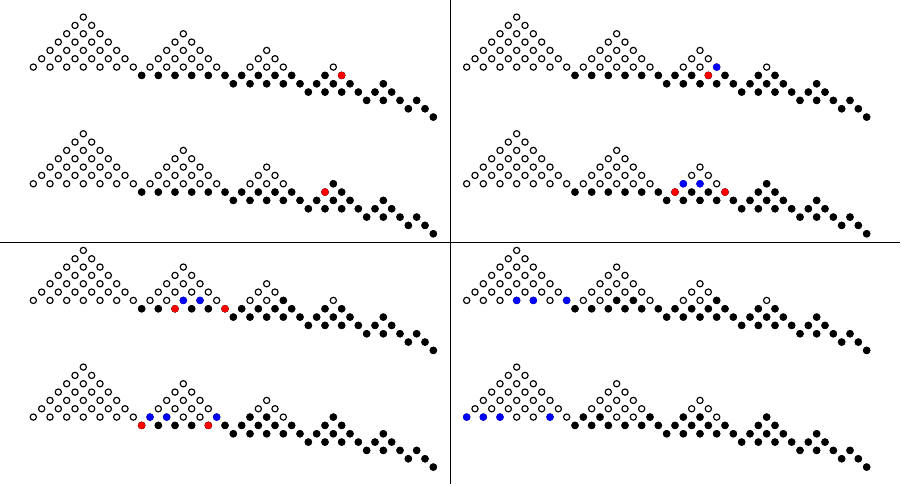}
    \caption{$T_{2n}$ order-two $\pro$ orbit generating algorithm example.}
    \label{TAlg}
\end{figure}

To generate the order-two orbits of $T_{2n}$, we again start with two copies of the lower half ideal, one of which includes the layer $n$, row $2n-1$ element. We toggle in reverse order, but do not remove row $2n-2$ elements, using the addition of row $2n-1$ elements in the next layer to preserve them in the order ideal. Once again, each row $2n-1$ element must be in exactly one of the order ideals. Elements that are not added for the sake of covering a row $2n-2$ element can be added without making the orbit longer if at least one of the element's neighbors from the same layer and row is included. In addition, the last two row $2n-1$ elements of each layer must have the same state of inclusion/exclusion as the first row $2n-1$ element in the toggle order (layer $n$). These last two properties ensure that no row $2n$ element is included at any point in the orbit. In a similar fashion as before, the alternation of the row $2n-1$ elements gives us an orbit of order two. Maintaining all of the row $2n-2$ elements and none of the row $2n$ elements prevents disruption of this alternation that would occur otherwise and increase the length of the orbit. Thus, we have the lemma:
\begin{lemma}
\label{lem:ordertwoTSSCPP}
    Every order-two $\pro$ orbit of $T_{2n}$ is constructed by the algorithm above.
\end{lemma}
An example of this process can be seen in Figure \ref{TAlg}. The red elements are the row $2n-2$ elements that need to be covered and some of the blue elements are the ones that do so. 

\begin{figure}[htbp]
    \centering
    \includegraphics[width=0.8\linewidth]{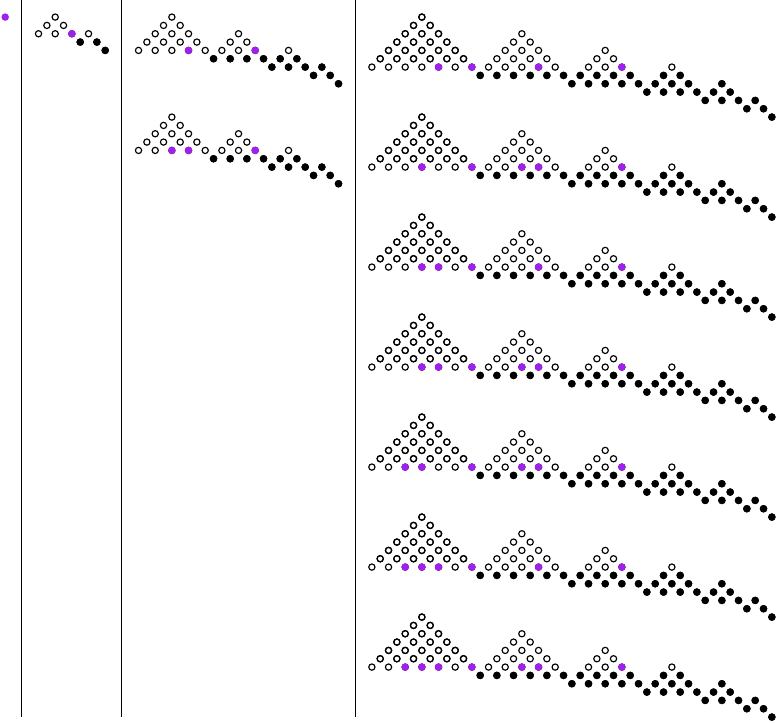}
    \caption{Order-two Pro orbit representatives for $T_2$, $T_4$, $T_6$, and $T_8$.}
    \label{2orbitsT}
\end{figure}

We can define another variation of a binary string encoding for these orbits. In particular, order-two promotion orbits of $T_{2n}$ can be encoded by a length $n^2$ binary string split into $n$ sections of lengths $1,3,...,2n-3,2n-1$, where the $k$-th section corresponds to the memberships of the layer $n-k+1$, row $2n-1$ elements (from right to left in the figures). For example, the generated orbit from Figure \ref{TAlg} can be represented by $0-100-01100-1011000$. We can generate these binary strings by section. We start with a 0 for the singleton section. To generate the next sections:
\begin{itemize}
    \item The first digits alternate section-by-section.
    \item The last two digits of each section after the first are 0's.
    \item `10' in a section forces a 1 in the next section at the position (counting from the left) occupied by that 0.
    \item `01' in a section forces a 0 in the next section at the position (counting from the left) occupied by that 1.
    \item Section $k$ has exactly $k$ maximal constant blocks.
    \item Any digit that is not fixed by one of the above rules must match one of its surrounding digits.
\end{itemize}
The order-two orbits from $T_{2n}$, each represented by the order ideal that does not include the layer $n$, row $2n-1$ element are shown in Figure \ref{2orbitsT} for $n=1,2,3,4$. 

\begin{figure}[htbp]
    \centering
    \includegraphics[width=1\linewidth]{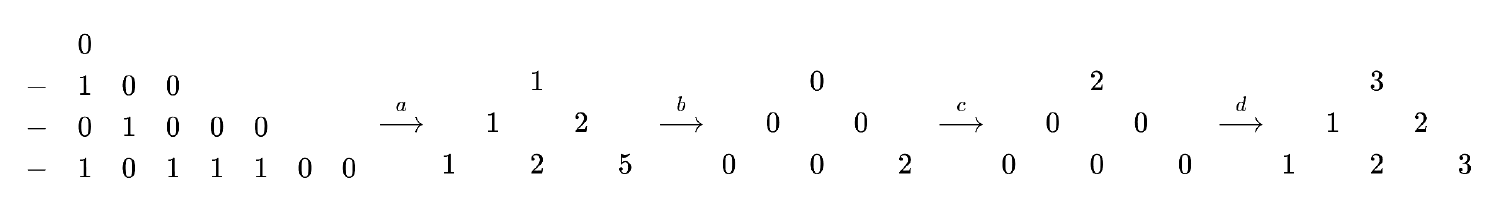}
    \caption{TSSCPP binary string encoding to magog triangle example. \\
    $a$: Blocks to entries. \\
    $b$: Subtract minimal magog triangle. \\
    $c$: Reverse southeast diagonals (equivalent to the rotation and reflection). \\
    $d$: Add minimal magog triangle.}
    \label{TSSCPP Bijection Example}
\end{figure}

The sizes of the blocks of these binary strings once again follow a certain interlacing. 
\begin{definition}
    An order $n$ magog triangle is a triangular array of integers:
    $$\begin{matrix}

&&&a_{1,1}
\\&&a_{2,1}&&a_{2,2}
\\&&&\vdots
\\1&&2&&\cdots&&n

\end{matrix}$$
with $1\leq a_{i,j}\leq n$ such that the rows are strictly increasing from left to right, there is a weak increase along the northeast diagonals, and $a_{i,j}+1\geq a_{i+1,j+1}$ for all $1\le j\le i\le n-1$.
$$\nearrow:\blacksquare\leq\blacksquare,\;\;\;\;\;\longrightarrow:\blacksquare<\blacksquare,\;\;\;\;\;\searrow:\blacksquare+1\geq\blacksquare$$
\end{definition}
Order $n$ magog triangles are known to be in bijection with TSSCPPs in a $2n\times2n\times2n$ box \cite{Zeilberger,StrikerTSSCPP,HolmlundStriker2015}. Again, the sections of these binary strings determine the rows of a magog triangle. We show this in the following theorem.
\begin{theorem}\label{thm:order2_TSSCPP}
There exists an explicit bijection between the order-two $\pro$ orbits of $T_{2n+2}$ and TSSCPPs in a $2n\times2n\times2n$ box.
\end{theorem}
\begin{proof}
    We prove this result by finding a bijection between TSSCPP binary string encodings of length $(n+1)^2$ and magog triangles of order $n$. 
    
    Given a TSSCPP binary string encoding of length $(n+1)^2$, we construct a certain triangular array in which the $k$-th section corresponds to the $(k-1)$-st row of the triangle, for $2\leq k\leq n+1$. The length of the first $j$ blocks corresponds to the $j$-th number in the row. From this, we have that these triangles have a strict increase along rows from left to right. The alternation of the first digit in each section and the `01'/`10' properties guarantee a strict increase along the southeast diagonals and a weak increase along the northeast diagonals. The last two digits in each section being 0 guarantees the bound $i+j-n\leq a_{i,j}\leq i+j-1$. 
    
    Taking this triangular array, subtracting the minimal magog triangle componentwise, rotating $\pi/4$ radians counterclockwise, reflecting vertically, and then adding back the minimal magog triangle gives precisely the conditions of magog triangles. See Figure \ref{TSSCPP Bijection Example}. 
    
    Conversely, given an order $n$ magog triangle, we can perform these same actions once more, as they are together an involution. This once more gives us a triangular array with strict increase along southeast diagonals and left to right across rows and weak increase along northeast diagonals. We again obtain the same bounds as before. From this, we can construct a TSSCPP binary string encoding with sections of lengths $1,3,5,...,2n-1,2n+1$. Start with a section of only the digit 0. The first digit should alternate section-by-section. Next, we use the same construction as before to match up blocks with the triangle entries. The remaining digits of each section are zeros, which gives us that section $\ell$ has $\ell$ blocks. This with the strict increase along southeast diagonals and weak increase along northeast diagonals forces the `01'/`10' properties. Thus, we have a valid TSSCPP binary string encoding.
\end{proof}

Rowmotion is a natural toggle group action that may be defined on any poset without regard to a lattice projection. (Recall the discussions from the introduction and Section~\ref{sec:lattice}.) To compute rowmotion, one toggles all poset elements from top to bottom, that is, in the reverse order of any linear extension. The study of TSSCPP rowmotion was the motivation for the definition of superpromotion in \cite{StrikerWilliams2012}. Using the toggle group element of \cite[Theorem 5.4]{StrikerWilliams2012} that conjugates between promotion and rowmotion, we obtain the following corollary.
\begin{corollary}\label{cor:order2_TSSCPP}
There exists an explicit bijection between the order-two rowmotion orbits of $T_{2n+2}$ and TSSCPPs in a $2n\times2n\times2n$ box.
\end{corollary}

\section*{Acknowledgments}
The authors thank  the developers of SageMath, 
which was useful in this research and Oliver Pechenik for helpful comments.
The authors were partially supported by NSF Grant DMS-2247089.
Striker was also partially supported by NSF Grant DMS-2554137 and Simons Foundation Gift MP-TSM-00002802.

\section*{AI Statement}
The authors did not use AI in the creation of this paper other than to write Sage code to check orthomesy on the ASM poset for $n=7$ and to check for typos and indexing consistency.

\bibliographystyle{plain}
\bibliography{references}

@article{MillsRobbinsRumsey1983,
    AUTHOR = {Mills, W. H. and Robbins, David P. and Rumsey, Jr., Howard},
     TITLE = {Alternating sign matrices and descending plane partitions},
   JOURNAL = {J. Combin. Theory Ser. A},
  FJOURNAL = {Journal of Combinatorial Theory. Series A},
    VOLUME = {34},
      YEAR = {1983},
    NUMBER = {3},
     PAGES = {340--359},
      ISSN = {0097-3165,1096-0899},
   MRCLASS = {05A15 (05B20)},
  MRNUMBER = {700040},
MRREVIEWER = {S.\ Milne},
       DOI = {10.1016/0097-3165(83)90068-7},
       URL = {https://doi.org/10.1016/0097-3165(83)90068-7},
}

@article{MillsRobbinsRumsey1986,
    AUTHOR = {Mills, W. H. and Robbins, David P. and Rumsey, Jr., Howard},
     TITLE = {Self-complementary totally symmetric plane partitions},
   JOURNAL = {J. Combin. Theory Ser. A},
  FJOURNAL = {Journal of Combinatorial Theory. Series A},
    VOLUME = {42},
      YEAR = {1986},
    NUMBER = {2},
     PAGES = {277--292},
      ISSN = {0097-3165,1096-0899},
   MRCLASS = {05A15},
  MRNUMBER = {847558},
MRREVIEWER = {Dennis\ Stanton},
       DOI = {10.1016/0097-3165(86)90098-1},
       URL = {https://doi.org/10.1016/0097-3165(86)90098-1},
}

@article{Zeilberger,
    AUTHOR = {Zeilberger, Doron},
     TITLE = {Proof of the alternating sign matrix conjecture},
    JOURNAL = {Electron. J. Combin.},
    FJOURNAL = {Electronic Journal of Combinatorics},
    VOLUME = {3},
      YEAR = {1996},
    NUMBER = {2},
     PAGES = {Research Paper 13, 84 pp.},
      ISSN = {1077-8926},
   MRCLASS = {05A10 (05A15 39A10)},
  MRNUMBER = {1392498},
MRREVIEWER = {David\ M.\ Bressoud},
       DOI = {10.37236/1271},
       URL = {https://doi.org/10.37236/1271},
}

@article {AndrewsTSSCPP,
    AUTHOR = {Andrews, George E.},
     TITLE = {Plane partitions. {V}. {T}he {TSSCPP} conjecture},
   JOURNAL = {J. Combin. Theory Ser. A},
  FJOURNAL = {Journal of Combinatorial Theory. Series A},
    VOLUME = {66},
      YEAR = {1994},
    NUMBER = {1},
     PAGES = {28--39},
      ISSN = {0097-3165,1096-0899},
   MRCLASS = {05A17 (11P81)},
  MRNUMBER = {1273289},
MRREVIEWER = {Edward\ A.\ Bender},
       DOI = {10.1016/0097-3165(94)90048-5},
       URL = {https://doi.org/10.1016/0097-3165(94)90048-5},
}

@article {KuperbergASMpf,
    AUTHOR = {Kuperberg, Greg},
     TITLE = {Another proof of the alternating-sign matrix conjecture},
   JOURNAL = {Internat. Math. Res. Notices},
  FJOURNAL = {International Mathematics Research Notices},
      VOLUME = {1996},
      YEAR = {1996},
    NUMBER = {3},
     PAGES = {139--150},
      ISSN = {1073-7928,1687-0247},
   MRCLASS = {05A15 (33D45 82B23)},
  MRNUMBER = {1383754},
MRREVIEWER = {Jiang\ Zeng},
       DOI = {10.1155/S1073792896000128},
       URL = {https://doi.org/10.1155/S1073792896000128},
}

@incollection {roby2016dac,
    AUTHOR = {Roby, Tom},
     TITLE = {Dynamical algebraic combinatorics and the homomesy phenomenon},
 BOOKTITLE = {Recent trends in combinatorics},
    SERIES = {IMA Vol. Math. Appl.},
    VOLUME = {159},
     PAGES = {619--652},
 PUBLISHER = {Springer, [Cham]},
      YEAR = {2016},
      ISBN = {978-3-319-24296-5; 978-3-319-24298-9},
   MRCLASS = {05-02 (05E18 06A07)},
  MRNUMBER = {3526426},
       DOI = {10.1007/978-3-319-24298-9\_25},
       URL = {https://doi.org/10.1007/978-3-319-24298-9_25},
}

@article {striker2017dac,
    AUTHOR = {Striker, Jessica},
     TITLE = {Dynamical algebraic combinatorics: promotion, rowmotion, and
              resonance},
   JOURNAL = {Notices Amer. Math. Soc.},
  FJOURNAL = {Notices of the American Mathematical Society},
    VOLUME = {64},
      YEAR = {2017},
    NUMBER = {6},
     PAGES = {543--549},
      ISSN = {0002-9920,1088-9477},
   MRCLASS = {05E99 (05E10)},
  MRNUMBER = {3585535},
       DOI = {10.1090/noti1539},
       URL = {https://doi.org/10.1090/noti1539},
}

@article{ElkiesKuperbergLarsenPropp1991,
    AUTHOR = {Elkies, Noam and Kuperberg, Greg and Larsen, Michael and
              Propp, James},
     TITLE = {Alternating-sign matrices and domino tilings. {I}},
   JOURNAL = {J. Algebraic Combin.},
  FJOURNAL = {Journal of Algebraic Combinatorics. An International Journal},
    VOLUME = {1},
      YEAR = {1992},
    NUMBER = {2},
     PAGES = {111--132},
      ISSN = {0925-9899,1572-9192},
   MRCLASS = {52C20 (05B45)},
  MRNUMBER = {1226347},
       DOI = {10.1023/A:1022420103267},
       URL = {https://doi.org/10.1023/A:1022420103267},
}

@book {StanleyEC1,
    AUTHOR = {Stanley, Richard P.},
     TITLE = {Enumerative combinatorics. {V}olume 1},
    SERIES = {Cambridge Studies in Advanced Mathematics},
    VOLUME = {49},
   EDITION = {Second},
 PUBLISHER = {Cambridge University Press, Cambridge},
      YEAR = {2012},
     PAGES = {xiv+626},
      ISBN = {978-1-107-60262-5},
   MRCLASS = {05-02 (05A15 06-02)},
  MRNUMBER = {2868112},
}

@article {StrikerTSSCPP,
    AUTHOR = {Striker, Jessica},
     TITLE = {Permutation totally symmetric self-complementary plane
              partitions},
   JOURNAL = {Ann. Comb.},
  FJOURNAL = {Annals of Combinatorics},
    VOLUME = {22},
      YEAR = {2018},
    NUMBER = {3},
     PAGES = {641--671},
      ISSN = {0218-0006,0219-3094},
   MRCLASS = {05A05 (06A07)},
  MRNUMBER = {3845753},
MRREVIEWER = {Nik\ Lygeros},
       DOI = {10.1007/s00026-018-0394-0},
       URL = {https://doi.org/10.1007/s00026-018-0394-0},
}

@incollection {ProppManyFaces,
    AUTHOR = {Propp, James},
     TITLE = {The many faces of alternating-sign matrices},
 BOOKTITLE = {Discrete models: combinatorics, computation, and geometry
              ({P}aris, 2001)},
    SERIES = {Discrete Math. Theor. Comput. Sci. Proc.},
    VOLUME = {AA},
     PAGES = {43--58},
 PUBLISHER = {Maison Inform. Math. Discr\`et. (MIMD), Paris},
      YEAR = {2001},
   MRCLASS = {05B30},
  MRNUMBER = {1888762},
MRREVIEWER = {David\ M.\ Bressoud},
}

@article{StrikerWilliams2012,
    AUTHOR = {Striker, Jessica and Williams, Nathan},
     TITLE = {Promotion and rowmotion},
   JOURNAL = {European J. Combin.},
  FJOURNAL = {European Journal of Combinatorics},
    VOLUME = {33},
      YEAR = {2012},
    NUMBER = {8},
     PAGES = {1919--1942},
      ISSN = {0195-6698,1095-9971},
   MRCLASS = {06A07 (05A19)},
  MRNUMBER = {2950491},
MRREVIEWER = {Luca\ Ferrari},
       DOI = {10.1016/j.ejc.2012.05.003},
       URL = {https://doi.org/10.1016/j.ejc.2012.05.003},
}

@article{CameronFonDerFlaass1995,
    AUTHOR = {Cameron, P. J. and Fon-Der-Flaass, D. G.},
     TITLE = {Orbits of antichains revisited},
   JOURNAL = {European J. Combin.},
  FJOURNAL = {European Journal of Combinatorics},
    VOLUME = {16},
      YEAR = {1995},
    NUMBER = {6},
     PAGES = {545--554},
      ISSN = {0195-6698,1095-9971},
   MRCLASS = {06A06},
  MRNUMBER = {1356845},
MRREVIEWER = {Gerhard\ Behrendt},
       DOI = {10.1016/0195-6698(95)90036-5},
       URL = {https://doi.org/10.1016/0195-6698(95)90036-5},
}

@article{Striker2011,
    AUTHOR = {Striker, Jessica},
     TITLE = {A unifying poset perspective on alternating sign matrices,
              plane partitions, {C}atalan objects, tournaments, and
              tableaux},
   JOURNAL = {Adv. in Appl. Math.},
  FJOURNAL = {Advances in Applied Mathematics},
    VOLUME = {46},
      YEAR = {2011},
    NUMBER = {1-4},
     PAGES = {583--609},
      ISSN = {0196-8858,1090-2074},
   MRCLASS = {06A07 (05A05 05A10 05E10)},
  MRNUMBER = {2794039},
MRREVIEWER = {Philippe\ Nadeau},
       DOI = {10.1016/j.aam.2010.02.007},
       URL = {https://doi.org/10.1016/j.aam.2010.02.007},
}

@article{banaian_orbitmesy,
  title={Orthomesy and Promotion on Self-Dual Posets},
  author={Banaian, Esther and Barnard, Emily and Chepuri, Sunita and Striker, Jessica},
   journal={Preprint},
  eprint={2508.19440},
  eprinttype = {arXiv},
  year = {2025},
  note={\arxiv{2508.19440}}
}

@article{propp_roby_homomesy_2015,
    AUTHOR = {Propp, James and Roby, Tom},
     TITLE = {Homomesy in products of two chains},
   JOURNAL = {Electron. J. Combin.},
  FJOURNAL = {Electronic Journal of Combinatorics},
    VOLUME = {22},
      YEAR = {2015},
    NUMBER = {3},
     PAGES = {Paper 3.4, 29},
      ISSN = {1077-8926},
   MRCLASS = {05E18 (06A07 06A11)},
  MRNUMBER = {3367853},
MRREVIEWER = {Konrad\ P.\ Pi\'oro},
       DOI = {10.37236/3579},
       URL = {https://doi.org/10.37236/3579},
}

@article {DilksPechenikStriker2017,
    AUTHOR = {Dilks, Kevin and Pechenik, Oliver and Striker, Jessica},
     TITLE = {Resonance in orbits of plane partitions and increasing
              tableaux},
   JOURNAL = {J. Combin. Theory Ser. A},
  FJOURNAL = {Journal of Combinatorial Theory. Series A},
    VOLUME = {148},
      YEAR = {2017},
     PAGES = {244--274},
      ISSN = {0097-3165,1096-0899},
   MRCLASS = {05A17 (05A05 05A15 05E10)},
  MRNUMBER = {3603321},
MRREVIEWER = {Kendra\ Killpatrick},
       DOI = {10.1016/j.jcta.2016.12.007},
       URL = {https://doi.org/10.1016/j.jcta.2016.12.007},
}

@article{Striker2015ToggleGroupHomomesy,
    AUTHOR = {Striker, Jessica},
     TITLE = {The toggle group, homomesy, and the {R}azumov-{S}troganov
              correspondence},
   JOURNAL = {Electron. J. Combin.},
  FJOURNAL = {Electronic Journal of Combinatorics},
    VOLUME = {22},
      YEAR = {2015},
    NUMBER = {2},
     PAGES = {Paper 2.57, 17},
      ISSN = {1077-8926},
   MRCLASS = {05E18 (06A06 82B05)},
  MRNUMBER = {3367300},
       DOI = {10.37236/5158},
       URL = {https://doi.org/10.37236/5158},
}

@article{HolmlundStriker2015,
    AUTHOR = {Holmlund, Vincent and Striker, Jessica},
     TITLE = {Totally symmetric self-complementary plane partition matrices
              and related polytopes},
   JOURNAL = {Ann. Comb.},
  FJOURNAL = {Annals of Combinatorics},
    VOLUME = {29},
      YEAR = {2025},
    NUMBER = {3},
     PAGES = {761--798},
      ISSN = {0218-0006,0219-3094},
   MRCLASS = {52B05},
  MRNUMBER = {4958423},
MRREVIEWER = {Geir\ Agnarsson},
       DOI = {10.1007/s00026-024-00723-0},
       URL = {https://doi.org/10.1007/s00026-024-00723-0},
}
\end{document}